\documentclass{amsart}
\usepackage{graphicx} 

\title{On Shelah's Local Dichotomy in Higher Arity}
\author{Alberto Miguel-Gómez}
\date{\today}
\address{Mathematisches Institut, Albert-Ludwigs-Universität Freiburg, D-79104 Freiburg,
Germany}
\email{alberto.miguel.gomez@math.uni-freiburg.de}

\input{header}

\begin{document}
\begin{abstract}
    A well-known result of Shelah proves that stability is the intersection of two larger classes of first-order theories: NIP and NSOP. More recently, Abd Aldaim has conjectured a similar dichotomy for the higher-arity versions of these properties, namely, that the class of $\text{NFOP}_2$ theories is the intersection of the classes of $\text{NIP}_2$ and $\text{NSOP}(2)$ theories. We provide a counterexample to a local strengthening of Abd Aldaim's conjecture by finding an SOP(2) structure with an NIP$_2$ FOP$_2$ formula, no Boolean combination of instances of which exhibits SOP(2). The example is an infinitary generalisation of Terry and Wolf's quadratic Green-Sanders example. 
\end{abstract}
\maketitle
\tableofcontents

\section{Introduction}
A well-known result of Shelah \cite[Theorem 4.1]{shelah1971stability} tells us that the class of stable theories is the intersection of two larger classes, namely, that of $\NIP$ theories and that of $\NSOP$ theories. Shelah's proof, in fact, obtains a local strengthening of this global result: in any arbitrary complete first-order theory $T$, if a formula is $\NIP$ and unstable, then there is some conjunction of positive and negative instances of the formula that witnesses $\SOP$. These three classification properties can be understood in terms of coding certain graphs or interpreting an order, and thus are in a sense ``binary''.

Shelah started in \cite{shelah2014ndependence} a new research programme focused on generalising classical binary dividing lines to higher arity. The notion of $n$-dependence has been significantly developed by Chernikov, Hempel, Palacín, Takeuchi, and others in several papers \cite{chernikov2019mekler,chernikov2019n,chernikov2021n,hempel2016n}. 
More recently, Terry and Wolf introduced a higher-arity notion of stability in \cite{terry2019stable}, with further combinatorial connections explored in \cite{terry2021irregular,terry2021higher}. Further model-theoretic results about the $\text{NFOP}_k$ hierarchy were proven by Abd Aldaim, Conant, and Terry in \cite{abd2025higher}. 
Abd Aldaim has also introduced in \cite{abd2025thesis} a higher-arity version of $\SOP$, using generalised indiscernibles with an appropriate indexing structure, which in the ternary case is denoted by $\SOP(2)$ (and ought not to be confused with $\SOP_2$). 

The following is a special case of a conjecture put forward by Abd Aldaim, which adapts Shelah's dichotomy to the higher-arity context.
\begin{conjecture}[\protect{\cite[Conjecture 5.4.10]{abd2025thesis}}]\thlabel{conjecture}
    A theory $T$ is $\NFOP_2$ iff it is $\NIP_2$ and $\NSOP(2)$.
\end{conjecture}
Abd Aldaim discusses why Shelah's original proof of the binary dichotomy does not generalise in \cite[pp. 127-128]{abd2025thesis}. In this paper, we will focus on a stronger, local version of Abd Aldaim's conjecture, also inspired by Shelah's result. The question is whether, in any theory where we have an $\NIP_2$ $\FOP_2$ formula, we can find some Boolean combination of instances of such a formula exhibiting $\SOP(2)$. This local version of Abd Aldaim's conjecture holds in several of the main examples of $\NIP_2$ $\FOP_2$ structures in the literature (see \thref{example-of-local}). 

The main result of this paper is that, in general, the local version of Abd Aldaim's \thref{conjecture} does not hold.
\begin{theorem}
    There exists a formula $\phi(x,y,z)$ in an $\SOP(2)$ theory $T$ which has $\FOP_2$ and $\NIP_2$ such that no Boolean combination of instances of $\phi(x,y,z)$ exhibits $\SOP(2)$.
\end{theorem}
The counterexample that we will develop in this paper is an infinitary generalisation of another finite construction which has been relevant towards understanding $k$-$\FOP_2$ for finite $k$. 
\begin{definition}
    Fix $p > 2$ prime and $n \geq 1$ odd. For $i \in [n]$, let 
    \begin{equation*}
        H_i := \{x\in \F_p^n : x_1 = \cdots = x_{i-1} = 0, x_i=1\}.
    \end{equation*}
    We define the \textbf{Green-Sanders $p$-example of dimension $n$} to be the subset $A_{\text{GS}}(p,n) := \bigcup_{i \in [n]} H_i \subseteq \F_p^n$.
\end{definition}
This set was used by Green and Sanders in \cite{green2015fourier} as a counterexample for $p \geq 3$ to the analogue of a structure theorem holding in $\F_2^n$, which, for each subset of $\F_2^n$, finds a subspace over which $A$ is sufficiently uniform. Later on, Terry and Wolf showed that the inclusion formula ``$x+y \in A_{\text{GS}}$'' admits long patterns of the order property, but has a uniform bound on its VC-dimension across $p > 2$. 

Terry and Wolf then developed a quadratic version of the stable regularity lemma for $k$-$\NFOP_2$ subsets of $\F_p^n$. In the binary case, the stable arithmetic regularity lemma \cite{terry2019stable} finds, for each $k$-stable subset $A \subseteq \F_p^n$, a linear decomposition of $\F_p^n$ where $A$ is either almost contained in or almost disjoint from each piece of this decomposition. Part of the power of this result comes from the fact that the decomposition admits no exceptions to this ``density close to 0 or 1'' behaviour of the relevant stable set. In the ternary case, Terry and Wolf \cite{terry2021higher} found, for each $k$-$\NFOP_2$ subset of $\F_p^n$, a quadratic decomposition of $\F_p^n$ where, for most of the pieces of such a decomposition, the $k$-$\NFOP_2$ subset is again either almost contained in or almost disjoint from that piece, where this time ``most'' means that the exceptional set is \textit{linear} (in the sense of being contained in a union of pieces of a linear decomposition). 

In the context of this result, Terry and Wolf developed the following construction as an example of a subset of $\F_p^n$ admitting no such decomposition. Fix a choice of symmetric $n \times n$-matrices $\{M_1,\dots,M_n\}$ over $\F_p^n$ with the property that every non-trivial linear combination of $M_1,\dots,M_n$ has rank $n$. This is possible whenever $n \geq 1$ is odd.
\begin{definition}
    Fix $p > 2$ prime and $n \geq 1$ odd. For $i \in [n]$, let
    \begin{equation*}
        Q_i := \{x \in \F_p^n : x^\top M_1 x = \cdots = x^\top M_{i-1} x = 0, x^\top M_i x = 1\}.
    \end{equation*}
    We define the \textbf{quadratic Green-Sanders $p$-example of dimension $n$} to be the subset $A_{\textnormal{QGS}}(p,n) := \bigcup_{i \in [n]} Q_i \subseteq \F_p^n$.
\end{definition}
Terry and Wolf showed in \cite{terry2021higher} that $A_{\text{QGS}}(p,n)$ has $k$-$\FOP_2$ for all $k \geq 1$ and sufficiently large odd $n \geq 1$. Gladkova later confirmed a conjecture that there is a uniform bound on the $\text{VC}_2$-dimension of $A_{\text{QGS}}(p,n)$ for all $p$ and $n$ \cite{gladkova2024conjecture}.

The main goal of this paper is to obtain a generalisation of this construction to the context of infinite-dimensional $\F_p$-vector spaces with a specific choice of bilinear forms, following Granger's work \cite{granger1999stability}. This will provide a counterexample to the local version of Abd Aldaim's conjecture. After recalling in \S2 the formal definitions of the model-theoretic properties discussed in this introduction, we first develop an infinitary analogue of the linear Green-Sanders example in \S3, proving quantifier elimination and NIP for this theory. 

Then, in \S4, we introduce the infinitary quadratic Green-Sanders example and show that the theory has $\SOP(2)$, but the inclusion formula ``$x+y+z \in A_{\textnormal{QGS}}$'' is $\NIP_2$ $\FOP_2$. In this section, we prove $\NIP_2$ for the (infinitary) quadratic Green-Sanders example by reducing this property to the (infinitary) linear Green-Sanders example being $\NIP$ via the Chernikov-Hempel Composition Lemma.

Finally, in \S5, we show that the infinitary quadratic Green-Sanders example refutes the local version of Abd Aldaim's conjecture. We achieve this by showing that no Boolean combination of instances of the formula ``$x+y+z \in A_{\text{QGS}}$'' exhibits $\SOP(2)$. An upper bound on the degree of $\SOP(2)$ exhibited by $A_{\text{QGS}}(p,n) \subseteq \F_p^n$ can be extracted from the proof, although we do not expect such a bound to be optimal.

\subsection*{Acknowledgments}
This paper was primarily developed during a London Mathematical Society Early Career Fellowship (ECF-2026-10) at the University of Cambridge, and completed at the University of Freiburg. The author also acknowledges support from Julia Wolf's Open Fellowship from the UK Engineering and Physical Sciences Research Council (EP/Z53352X/1), which helped facilitate his wider academic engagement during this time. The author would like to heartily thank Julia Wolf for her constant support and invaluable help during the research leading to this paper, and Amador Martin-Pizarro for very insightful comments and suggestions.

\subsection*{AI Declaration}
In the early stages of this project, ChatGPT 5.6 was used to check proofs of preliminary results, which do not appear in this paper. From that early usage, the only contribution to the present work was ChatGPT 5.6's suggestion to use the Chernikov-Hempel Composition Lemma as an alternative approach to proving $\text{NIP}_2$ in place of the more direct adaptation of Gladkova's finitary argument. This suggestion involved using Touchard's framework for valued vector spaces. The author instead developed an infinitary linear Green-Sanders construction, thus linking the $\NIP_2$ness of the quadratic version to the $\NIP$ness of the linear one, which the author finds conceptually more compelling. This construction, the rest of the definitions and proofs, and the text of this paper are entirely due to the author, and have not been checked by any AI. ChatGPT 6 has also been used in literature search.
\section{Preliminaries}
In this section, fix a complete $\mathcal{L}$-theory $T$ with infinite models. For the rest of this paper, given $k < \omega$, we write $[k] = \{0,\dots,k-1\}$. We begin by recalling the traditional ``binary'' classification properties which appear in Shelah's dichotomy.
\begin{definition}\thlabel{binary-props}
    Let $M \models T$ and $\phi(\bar{x},\bar{y})$ be an $\mathcal{L}(M)$-formula. Fix $k \geq 2$.
    \begin{enumerate}[(i)]
        \item We say $\phi(\bar{x},\bar{y})$ has the \textbf{$k$-order property} (or \textbf{$k$-OP}) if there exist tuples $(\bar{a}_i)_{i<k}$ in $M^{\size{\bar{x}}}$ and $(\bar{b}_i)_{i < k}$ in $M^{\size{\bar{y}}}$ such that, for all $i,j < k$, 
        \begin{equation*}
            M \models \phi(\bar{a}_i,\bar{b}_j) \iff i \leq j.
        \end{equation*}
        We say $\phi(\bar{x},\bar{y})$ is \textbf{stable} if it does not have the $k$-OP for some $k < \omega$. We say $T$ is \textbf{stable} if every formula is stable.
        \item We say $\phi(\bar{x},\bar{y})$ has the \textbf{$k$-independence property} (or \textbf{$k$-IP}) if there exist tuples $(\bar{a}_i)_{i < k}$ in $M^{\size{\bar{x}}}$ and $(\bar{b}_S)_{S \subseteq [k]}$ in $M^{\size{\bar{y}}}$ such that, for all $i < k$ and $S \subseteq [k]$, 
        \begin{equation*}
            M \models \phi(\bar{a}_i, \bar{b}_S) \iff i \in S.
        \end{equation*}
        We say $\phi(\bar{x},\bar{y})$ is \textbf{NIP} if it does not have $k$-IP for some $k < \omega$. We say $T$ is \textbf{NIP} if every formula is NIP.
        \item We say $\phi(\bar{x},\bar{y})$ has the \textbf{$k$-strict order property} (or \textbf{$k$-SOP}) if there exist tuples $(\bar{a}_i)_{i<k}$ in $M^{\size{\bar{y}}}$ such that, for all $i,j < k$, 
        \begin{equation*}
            M \models \forall \bar{x}(\phi(\bar{x},\bar{a}_i) \to \phi(\bar{x},\bar{a}_j)) \iff i \leq j.
        \end{equation*}
        We say $\phi(\bar{x},\bar{y})$ is \textbf{NSOP} if it does not have the $k$-SOP for some $k < \omega$. We say $T$ is \textbf{NSOP} if every formula is NSOP.
    \end{enumerate}
\end{definition}
It is immediate from the definitions that every $k$-stable formula is $k$-NIP, and that if $\phi(\bar{x},\bar{y})$ has $k$-SOP, then $\psi(\bar{y},\bar{z}) := \forall \bar{x}(\phi(\bar{x},\bar{y}) \to \phi(\bar{x},\bar{z}))$ is $k$-unstable; in particular, every stable theory is NIP and NSOP. Shelah proved a dichotomy proving that the converse holds, namely, that every theory which is both NIP and NSOP is also stable. But this global result (i.e., at the level of theories) is a consequence of a stronger local result (i.e., at the level of formulas). In line with the finitary theme of this paper, Shelah's proof, using an adequate notion of indiscernibility to be introduced in a later section, yields a local and finitary version (we claim no optimality).
\begin{definition}
    For $n,k,r,N < \omega$, we write $N \to (n)^k_r$ if, for any $r$-colouring $f \colon [N]^k \to \{0,\dots,r-1\}$, there is a subset $X \subseteq [N]$ with $\size{X} = n$ such that $f \restriction [X]^k$ is monochromatic. Given $n,k,r < \omega$, the smallest $N < \omega$ such that $N \to (n)^k_r$ (which exists by Ramsey's theorem) is denoted $R^{(k)}(n,r)$.
\end{definition}
\begin{fact}\thlabel{shelah}
    For $k \geq 2$ and $m \geq 3$, let $N \geq R^{(k)}(k + (m-2)(k-1), 2^{2^{k+1}})$. Suppose that $\phi(\bar{x},\bar{y})$ has $N$-$\textnormal{OP}$ but is $k$-$\NIP$. Then there is a formula $\psi(\bar{x},\bar{y})$ which is the conjunction of $\phi(\bar{x},\bar{y})$ and $k-2$ positive and negative instances of $\phi(\bar{x},\bar{y})$ that exhibits $m$-$\SOP$.
\end{fact}
A recent programme in neostability theory seeks higher-arity analogues of these traditional binary properties. In this paper, we will consider the following three, which correspond, respectively, with the three properties defined in \thref{binary-props}.
\begin{definition}
    Let $M \models T$ and $\phi(\bar{x},\bar{y})$ be an $\mathcal{L}(M)$-formula. Fix $k \geq 2$. 
    \begin{enumerate}[(i)]
        \item We say $\phi(\bar{x},\bar{y},\bar{z})$ has the \textbf{$k$-functional order property} (or \textbf{$k$-FOP$_2$}) if there exist tuples $(\bar{a}_i)_{i < k}$ in $M^{\size{\bar{x}}}$, $(\bar{b}_i)_{i < k}$ in $M^{\size{\bar{y}}}$, and $(\bar{c}_f)_{f \colon [k] \to [k]}$ in $M^{\size{\bar{z}}}$ such that, for all $i,j < k$ and $f \colon [k] \to [k]$, 
        \begin{equation*}
            M \models \phi(\bar{a}_i,\bar{b}_j,\bar{c}_f) \iff j \leq f(i).
        \end{equation*}
        We say $\phi(\bar{x},\bar{y},\bar{z})$ is $\mathbf{NFOP_2}$ if it does not have $k$-FOP$_2$ for some $k < \omega$. We say $T$ is $\mathbf{NFOP_2}$ if every formula is $\NFOP_2$.
        \item We say $\phi(\bar{x},\bar{y},\bar{z})$ has the \textbf{$k$-$2$-independence property} (or \textbf{$k$-NIP$_2$}) if there exist tuples $(\bar{a}_i)_{i < k}$ in $M^{\size{\bar{x}}}$, $(\bar{b}_i)_{i < k}$ in $M^{\size{\bar{y}}}$, and $(\bar{c}_S)_{S \subseteq [k]^2}$ in $M^{\size{\bar{z}}}$ such that, for all $i,j < k$ and $S \subseteq [k]^2$, 
        \begin{equation*}
            M \models \phi(\bar{a}_i,\bar{b}_j,\bar{c}_S) \iff (i,j) \in S.
        \end{equation*}
        We say $\phi(\bar{x},\bar{y},\bar{z})$ is $\mathbf{NIP_2}$ if it does not have $k$-IP$_2$ for some $k < \omega$. We say $T$ is $\mathbf{NIP_2}$ if every formula is $\NIP_2$. 
        \item We say $\phi(\bar{x},\bar{y},\bar{z})$ has the \textbf{$k$-$2$-strict order property} (or \textbf{$k$-SOP(2)}) if, for any linear order $\leq$ on $[k]^2$, there exist tuples $(\bar{a}_i)_{i < k}$ in $M^{\size{\bar{y}}}$ and $(\bar{b}_i)_{i < k}$ in $M^{\size{\bar{z}}}$ such that, for all $(i,j),(\ell,m) \in [k]^2$, 
        \begin{equation*}
            M \models \forall \bar{x}(\phi(\bar{x},\bar{a}_i,\bar{b}_j) \to \phi(\bar{x},\bar{a}_\ell,\bar{b}_m)) \iff (i,j) \leq (\ell,m).
        \end{equation*}
        We say $\phi(\bar{x},\bar{y},\bar{z})$ is \textbf{NSOP(2)} if it does not have $k$-SOP(2) for some $k < \omega$. We say $T$ is \textbf{NSOP(2)} if every formula is NSOP(2).
    \end{enumerate}
\end{definition}
If a formula is $k$-$\NFOP_2$, then it is $k$-$\NIP_2$ (cf., \cite[Lemma 3.2]{terry2021higher}). We can also provide a finitary analogue of the implication that Abd Aldaim proves in \cite[Proposition 5.4.7(a)]{abd2025thesis}.
\begin{lemma}
    Fix $k \geq 2$. If the formula $\phi(\bar{x},\bar{y},\bar{z})$ has $k^k$-$\SOP(2)$, then, for $\bar{w} = \bar{u}\bar{v}$ with $|\bar{u}| = |\bar{y}|$ and $|\bar{v}| = |\bar{z}|$, the formula $\theta(\bar{z},\bar{w},\bar{y}) := \forall \bar{x}(\phi(\bar{x},\bar{y},\bar{z}) \to \phi(\bar{x},\bar{u},\bar{v}))$ has $k$-$\FOP_2$.
\end{lemma}
\begin{proof}
    Suppose $\phi(\bar{x},\bar{y},\bar{z})$ has $k^k$-$\SOP(2)$. Enumerate the set of functions $k \to k$ by $\{f_i\}_{i < k^k}$. Without loss, we may assume $f_0 = \id$. Let us define an ordering $\leq$ on $[k^k] \times [k]$ by 
    \begin{equation*}
        (i,j) \leq (\ell,m) \iff (f_\ell(m),\ell,m) \leq_{\text{lex}} (f_i(j),i,j). 
    \end{equation*}
    Extending this arbitrarily to an ordering on $[k^k] \times [k^k]$, we can find by $k^k$-SOP(2) tuples $(\bar{a}_i)_{i < k^k}$ and $(\bar{b}_i)_{i < k^k}$ such that $M \models \forall \bar{x}(\phi(\bar{x},\bar{a}_i,\bar{b}_j) \to \phi(\bar{x},\bar{a}_\ell,\bar{b}_m))$ iff $(i,j) \leq (\ell,m)$ for all $i,\ell <k^k$ and $j,m < k$ in the chosen ordering. Let $\bar{a}'_i := \bar{b}_i$, $\bar{b}'_j = \bar{a}_0\bar{b}_j$, and $\bar{c}_{f_\ell} := \bar{a}_\ell$. Let $\bar{w} = \bar{u}\bar{v}$, and define $\theta(\bar{z},\bar{w},\bar{y})$ as in the statement. Then, for all $\ell < k^k$ and $i,j < k$, we have 
    \begin{equation*}
        M \models \theta(\bar{a}'_i,\bar{b}_j,\bar{c}_{f_\ell}) \iff M \models \forall \bar{x}(\phi(\bar{x},\bar{a}_\ell,\bar{b}_i) \to \phi(\bar{x},\bar{a}_{0}, \bar{b}_j)) \iff j \leq f_\ell(i),
    \end{equation*}
    since $(0,j) \leq_{\text{lex}} (\ell,i)$ for all $\ell \neq 0$. Thus, this witnesses $k$-FOP$_2$.
\end{proof}
\begin{example}\thlabel{example-of-local}
    A prominent example of an infinite $\FOP_2$ $\NIP_2$ structure is $\mathcal{H}_2$ (see \cite[Proposition 3.27]{abd2025higher}). This is a structure in the language $\mathcal{L}_2 = \{P_1,P_2,P_3,<,<_2, R\}$, where $P_1,P_2,P_3$ are unary predicates, $<$ a binary relation, $<_2$ a 4-ary relation, and $R$ a ternary relation. In $\mathcal{H}_2$, the predicates $P_1,P_2$ and $P_3$ form a partition of vertices with an ordering $<$ such that $P_1 < P_2 < P_3$ and hyperedge relation $R$. Additionally, the relation $<_2$ defines a linear order on $P_1 \times P_2$. The defining property of $\mathcal{H}_2$ is that, for all $(x_0,x_1),(y_0,y_1) \in P_1 \times P_2$ and $z,w \in P_3$, 
    \begin{equation}\tag{$\star$}
        (x_0,x_1) \leq_2 (y_0,y_1) \text{ and } R(y_0,y_1,w) \text{ and } w \leq z \implies R(x_0,x_1,z).
    \end{equation}
    Abd Aldaim, Conant, and Terry verify that the $\mathcal{L}_2$-theory of $\mathcal{H}_2$ is $\NIP_2$, but the hyperedge relation $R(x,y,z)$ exhibits $\FOP_2$. 

    We now claim that $R(x,y,z)$ also has $k$-$\SOP(2)$ for all $k < \omega$ in $\mathcal{H}_2$. Indeed, fix some $k < \omega$ and an ordering $\leq$ on $[k]^2$. Let $G$ be a 3-partite 3-uniform hypergraph, with parts $P_1(G),P_2(G)$ and $P_3(G)$ of size $k$, such that $\leq$ is interpreted as an ordering on $P_1 \times P_2$. Choose a linear ordering $<'$ on $G$ arbitrarily such that $P_1(G) <' P_2(G) <' P_3(G)$. Define a hyperedge relation $R$ on $G$ satisfying $(\star)$ with $\leq$ and $<$. Then, by definition, the $\mathcal{L}_2$-structure $G$ is a finite model of $T_2$, and thus embeds into $\mathcal{H}_2$. Moreover, by $(\star)$ and choosing appropriate elements from $P_3(\mathcal{H}_2)$, we can observe that $\mathcal{H}_2$ exhibits $k$-SOP(2) with the formula $R(x,y,z)$.  

    Let us remark, in passing, that $\mathcal{H}_2$ may also be seen as the Fraïssé limit of the finite 3-hypergraphs from \cite[Example D.5]{terry2021irregular} (under suitable expansions).
\end{example}
\section{A prelude: linear Green-Sanders}
Fix $p > 2$ and work in the infinite-dimensional $\F_p$-vector space $\F_p^{(\omega)}$. Choose an $\F_p$-basis $(e_i)_{i < \omega}$ of $\F_p^{(\omega)}$. To build the linear Green-Sanders example in this context, we need to look at the first non-zero coordinate of vectors in $\F_p^{(\omega)}$ with respect to such a basis. In this vector space, this operation defines a \textit{valuation} in the sense of \cite{kuhlmann1997ax}, and relative quantifier elimination results have already been obtained for valued vector fields by Touchard in \cite{touchard2021model}. However, we need to keep track of more structure, as we also want to detect the value of the first non-zero coordinate (when it exists). We will thus provide a self-contained proof of quantifier elimination in the appropriate language.

Let $\mathcal{L}_{\F_p\text{-vect}}$ be the usual language of $\F_p$-vector spaces (since we work over $\F_p$, it is not necessary to add the ``linear independence'' predicates from \cite{abd2025higher}). Let $\mathcal{L}' := \mathcal{L}_{\F_p\text{-vect}} \cup \{L_\lambda(x) : \lambda \in \F_p\} \cup \{\Gamma,<, s,0,\infty\} \cup \{\text{fnz}(x)\}$, where $\text{fnz}$ is a function $V \to \Gamma$ (this adapts the notation from \cite{gladkova2024conjecture}). 

We turn $\F_p^{(\omega)}$ into an $\mathcal{L}'$-structure by fixing an $\F_p$-basis $(e_i)_{i < \omega}$ of $\F_p^{(\omega)}$, writing each element $v \in \F_p^{(\omega)}$ as $v = \sum_{i<\omega} v_ie_i$, letting $\Gamma = \omega \cup \{\infty\}$ with its natural ordering and successor operation, and defining:
\begin{itemize}
    \item $\F_p^{(\omega)} \models L_\lambda(v)$ iff either $v = 0$ and $\lambda = 0$, or there is $L = \min\{i < \omega : v_i \neq 0\}$ and $v_L = \lambda$.
    \item $\F_p^{(\omega)} \models \text{fnz}(v) = i$ iff $i = \infty$ and $v = 0$, or $i = \min\{j < \omega : v_j \neq 0\}$. 
\end{itemize} 
In other words, the predicate fnz is the valuation on $\F_p^{(\omega)}$ given by the first non-zero coordinate with respect to the chosen $\F_p$-basis, and the predicates $L_\lambda$ capture the additional information of the value the vector takes on that first coordinate. Observe that the Green-Sanders example $A_{\text{GS}}$ is to be identified with $L_{1}(x)$. Let $T_{\textnormal{GS}} := \text{Th}_{\mathcal{L}'}(\F_p^{(\omega)})$. The first goal of this section is to prove that $T_{\text{GS}}$ admits QE in $\mathcal{L}'$. We will then use this result to deduce that $T_{\text{GS}}$ is NIP. 
\begin{remark}\label{rem:induced-assignment}
    Fix $\F_p$-linearly independent vectors $v_0,v_1,\dots,v_n\in \F_p^{(\omega)}$. We want to capture the information about the first non-zero coordinates and their values for each linear combination of these vectors. To do this, for each $\mu_0,\dots,\mu_n \in \F_p$, we may define $\lambda(\mu_0,\dots,\mu_n)$ to be the unique $\lambda \in \F_p$ such that 
    \begin{equation*}
        \F_p^{(\omega)} \models L_\lambda(\mu_0 w + \sum_{i=1}^n \mu_i v_i),
    \end{equation*}
    and let $k(\mu_0,\dots,\mu_n)$ be the unique $k \in \omega \cup \{\infty\}$ such that 
    \begin{equation*}
        \F_p^{(\omega)} \models \text{fnz}(\mu_0 w + \sum_{i=1}^n \mu_i v_i) = k.
    \end{equation*}
    Observe that the tuple $(\lambda(\bar{\mu}),k(\bar{\mu}))_{\bar{\mu} \in \F_p^{n+1}}$, together with any possible $\F_p$-linear dependencies, completely determines the quantifier-free $\mathcal{L}'$-type of $v_0,\dots,v_n$. 
\end{remark}
As quantifier-free types are given by the tuples $(\lambda(\bar{\mu}),k(\bar{\mu}))_{\bar{\mu}\in\F_p^{n+1}}$ as above, we may determine their properties axiomatically as follows.
\begin{definition}\label{def:linear-assignment}
    Let $M \models T_{\textnormal{GS}}$. Fix $n < \omega$. We call a $p^{n+1}$-tuple $(\lambda(\bar{\mu}),k(\bar{\mu}))_{\bar{\mu} \in \F_p^{n+1}}$ with $\lambda(\bar{\mu}) \in \F_p$ and $k(\bar{\mu}) \in \Gamma(M)$ a \textbf{linear ($n$-)assignment}. 

    We say a linear assignment $(\lambda(\bar{\mu}),k(\bar{\mu}))_{\bar{\mu} \in \F_p^{n+1}}$ is \textbf{coherent} if the following hold:
    \begin{enumerate}[(a)]
        \item $\lambda(\mu_0,\dots,\mu_n) = 0$ iff $k(\mu_0,\dots,\mu_n) = \infty$. 
        \item For all $0 \neq \tau \in \F_p$, we have that $k(\tau \mu_0, \dots,\tau \mu_n) = k(\mu_0,\dots,\mu_n)$ and $\lambda(\tau\mu_0,\dots,\tau\mu_n) = \tau\lambda(\mu_0,\dots,\mu_n)$. 
        \item If $k(\mu_0,\dots,\mu_n) < k(\nu_0,\dots,\nu_n)$, then $k(\mu_0 + \nu_0,\dots,\mu_n+\nu_n) = k(\mu_0,\dots,\mu_n)$ and $\lambda(\mu_0+\nu_0,\dots,\mu_n + \nu_n) = \lambda(\mu_0,\dots,\mu_n)$. 
        \item If $k(\mu_0,\dots,\mu_n) = k(\nu_0,\dots,\nu_n)$ and $\lambda(\mu_0,\dots,\mu_n) + \lambda(\nu_0,\dots,\nu_n) = \rho \neq 0$, then $k(\mu_0 + \nu_0,\dots,\mu_n + \nu_n) = k(\mu_0,\dots,\mu_n)$ and $\lambda(\mu_0 + \nu_0,\dots,\mu_n + \nu_n) = \rho$. 
        \item If $k(\mu_0,\dots,\mu_n) = k(\nu_0,\dots,\nu_n) < \infty$ and $\lambda(\mu_0,\dots,\mu_n) + \lambda(\nu_0,\dots,\nu_n) = 0$, then $k(\mu_0 + \nu_0,\dots,\mu_n + \nu_n) > k(\mu_0,\dots,\mu_n)$.
    \end{enumerate}
    
    Given $\F_p$-linearly independent vectors $v_0,\dots,v_{n+1} \in \F_p^{(\omega)}$, we call the assignment $(\lambda(\bar{\mu}),k(\bar{\mu}))_{\bar{\mu} \in \F_p^{n+1}}$ from Remark \ref{rem:induced-assignment} the \textbf{linear assignment induced by $\{v_0,v_1,\dots,v_n\}$}. One can easily verify that this linear assignment is coherent.
\end{definition}
We aim to prove the extension property required for QE, telling us that we can find realisations of one-point extensions of quantifier-free types. To do this, we need a notion of the extensions that we may find, which by the definition above corresponds to determining which assignments can be realised, given some already chosen vectors in $\F_p^{(\omega)}$. 
\begin{definition}\label{def:compatible-assignment}
    Let $M \models T_{\textnormal{GS}}$ and $v_1,\dots,v_n \in M$ be $\F_p$-linearly independent vectors. A linear $(n+1)$-assignment $(\lambda(\bar{\mu}),k(\bar{\mu}))_{\bar{\mu} \in \F_p^{n+1}}$ is \textbf{compatible with $\{v_1,\dots,v_n\}$} if it is coherent and the restriction to tuples $\mu_0,\dots,\mu_n \in \F_p^{n+1}$ such that $\mu_0 = 0$ is precisely the linear $n$-assignment induced by $\{v_1,\dots,v_n\}$. 
\end{definition}
\begin{remark}
    The linear assignment induced by $\{w,v_1,\dots,v_n\}$ is always compatible with $\{v_1,\dots,v_n\}$. 
\end{remark}
\begin{lemma}\thlabel{ext-property}
    The $\mathcal{L}'$-structure $(\F_p^{(\omega)}, \omega \cup \{\infty\})$ satisfies the following:
    \begin{enumerate}
        \item[$(\P)$] For any $\F_p$-linearly independent $v_1,\dots,v_n \in \F_p^{(\omega)}$ and any linear $(n+1)$-assignment $(\lambda(\bar{\mu}), k(\bar{\mu}))_{\bar{\mu}\in \F_p^{n+1}}$ with $\lambda(\bar{\mu}) \in \F_p$ and $k(\bar{\mu}) \in \omega \cup \{\infty\}$ that is compatible with $\{v_1,\dots,v_n\}$, there is some $w \in \F_p^{(\omega)}$ such that, for any $\tau_0,\dots,\tau_n \in \F_p$:
        \begin{enumerate}[(i)]
            \item $\F_p^{(\omega)} \models L_{\lambda(\tau_0,\dots,\tau_n)}(\tau_0w + \sum_{i=1}^n \tau_i v_i)$. 
            \item $\F_p^{(\omega)} \models \textnormal{fnz}(\tau_0w + \sum_{i=1}^n \tau_i v_i) = k(\tau_0,\dots,\tau_n)$.
        \end{enumerate}
    \end{enumerate}
\end{lemma}
In particular, each of the sentences expressing $(\P)$ for a choice of linear assignment lies in $T_{\text{GS}}$. 

In order to prove the above result, we first need a few lemmas about coherent linear assignments. 
\begin{lemma}\thlabel{technical-coherence}
    Let $(\lambda,k)$ be a coherent linear $(n+1)$-assignment, and let $\bar{\mu},\bar{\rho} \in \F_p^{n+1}$ be such that $\mu_0,\rho_0 \neq 0$. If $k(\mu_0,\dots,\mu_n) = k(\rho_0,\dots,\rho_n)$, then exactly one of the following holds:
    \begin{enumerate}[(i)]
        \item $k(\mu_0,\dots,\mu_n) < k(0,\rho_1 - \frac{\rho_0\mu_1}{\mu_0},\dots,\rho_n - \frac{\rho_0\mu_n}{\mu_0})$ and 
    \begin{equation*}
        \lambda(\rho_0,\dots,\rho_n) = \frac{\rho_0}{\mu_0} \lambda(\mu_0,\dots,\mu_n).
    \end{equation*}
    \item $k(\mu_0,\dots,\mu_n) = k(0,\rho_1 - \frac{\rho_0\mu_1}{\mu_0},\dots,\rho_n - \frac{\rho_0\mu_n}{\mu_0})$ and
    \begin{equation*}
        \lambda(\rho_0,\dots,\rho_n) = \frac{\rho_0}{\mu_0}\lambda(\mu_0,\dots,\mu_n) + \lambda\bigg(0,\rho_1 - \frac{\rho_0\mu_1}{\mu_0},\dots,\rho_n - \frac{\rho_0\mu_n}{\mu_0}\bigg).
    \end{equation*}
    \end{enumerate}
\end{lemma}
\begin{proof}
    First, observe that, by (b), (d) and (e) from coherence,
    \begin{align*}
        k\bigg(0, \rho_1 - \frac{\rho_0 \mu_1}{\mu_0},\dots,\rho_n - \frac{\rho_0 \mu_n}{\mu_0}\bigg) &= k\bigg(\rho_0 - \frac{\rho_0\mu_0}{\mu_0}, \rho_1 - \frac{\rho_0 \mu_1}{\mu_0},\dots,\rho_n - \frac{\rho_0 \mu_n}{\mu_0}\bigg) \\
        &\geq \min\{k(\rho_0,\dots,\rho_n), k(\mu_0,\dots,\mu_n)\} \\
        &= k(\mu_0,\dots,\mu_n).
    \end{align*}

    Assume first that $k(\mu_0,\dots,\mu_n) < k(0,\rho_1 - \frac{\rho_0\mu_1}{\mu_0},\dots,\rho_n - \frac{\rho_0\mu_n}{\mu_0})$. Then, since $(\rho_0,\dots,\rho_n) = \frac{\rho_0}{\mu_0}(\mu_0,\dots,\mu_n) + (0,\rho_1 - \frac{\rho_0\mu_1}{\mu_0},\dots,\rho_n - \frac{\rho_0\mu_n}{\mu_0})$, it follows from (c) directly that
    \begin{equation*}
        \lambda(\rho_0,\dots,\rho_n) = \frac{\rho_0}{\mu_0}\lambda(\mu_0,\dots,\mu_n).
    \end{equation*}

    Assume now $k(\mu_0,\dots,\mu_n) = k(0,\rho_1 - \frac{\rho_0\mu_1}{\mu_0},\dots,\rho_n - \frac{\rho_0\mu_n}{\mu_0})$. If $k(\mu_0,\dots,\mu_n) = \infty$, then by the above $k(0,\rho_1 - \frac{\rho_0\mu_1}{\mu_0},\dots,\rho_n - \frac{\rho_0\mu_n}{\mu_0}) = \infty$, and thus the second equality follows automatically by (a) from coherence.

    So we may assume that $k(\mu_0,\dots,\mu_n) < \infty$. Suppose, for contradiction, that 
    \begin{equation*}
        \frac{\rho_0}{\mu_0}\lambda(\mu_0,\dots,\mu_n) + \lambda\bigg(0,\rho_1 - \frac{\rho_0\mu_1}{\mu_0},\dots,\rho_n - \frac{\rho_0\mu_n}{\mu_0}\bigg) = 0.
    \end{equation*}
    Then, by (e) from coherence, we must have that
    \begin{equation*}
        k\bigg(\frac{\rho_0\mu_0}{\mu_0}+0, \dots,\frac{\rho_0\mu_n}{\mu_0} + \rho_n - \frac{\rho_0\mu_n}{\mu_0}\bigg) = k(\rho_0,\dots,\rho_n) > k(\mu_0,\dots,\mu_n),
    \end{equation*}
    which contradicts our assumption.

    Hence, $\frac{\rho_0}{\mu_0}\lambda(\mu_0,\dots,\mu_n) + \lambda(0,\rho_1 - \frac{\rho_0\mu_1}{\mu_0},\dots,\rho_n - \frac{\rho_0\mu_n}{\mu_0}) \neq 0$. Thus, applying (b) and (d) from coherence we obtain that
    \begin{align*}
        \frac{\rho_0}{\mu_0}\lambda(\mu_0,\dots,\mu_n)& + \lambda\bigg(0,\rho_1 - \frac{\rho_0\mu_1}{\mu_0},\dots,\rho_n - \frac{\rho_0\mu_n}{\mu_0}\bigg) 
        = \lambda(\rho_0,\rho_1,\dots,\rho_n),
    \end{align*}
    as required.
\end{proof}
\begin{lemma} \thlabel{some-other-condition}
    Let $(\lambda,k)$ be a coherent linear assignment, and let $\bar{\mu},\bar{\rho} \in \F_p^{n+1}$ be such that $\mu_0,\rho_0 \neq 0$. Suppose that $k(\mu_0,\dots,\mu_n) = k(\rho_0,\dots,\rho_n) =:k^*$ and $\lambda(\rho_0,\dots,\rho_n) = \frac{\rho_0}{\mu_0}\lambda(\mu_0,\dots,\mu_n)$. Then either $k^* = \infty$ or 
    \begin{equation*}
        k(0, \rho_0\mu_1 - \mu_0 \rho_1,\dots, \rho_0 \mu_n - \mu_0 \rho_n) > k^*.
    \end{equation*}
\end{lemma}
\begin{proof}
    Simply observe that, since $\lambda(\rho_0,\dots,\rho_n) = \frac{\rho_0}{\mu_0}\lambda(\mu_0,\dots,\mu_n)$, it follows that $\rho_0\lambda(\mu_0,\dots,\mu_n) - \mu_0 \lambda(\rho_0,\dots,\rho_n) = 0$, and thus the result follows from (e).
\end{proof}
\begin{proof}[Proof of \thref{ext-property}]
    Let $k_{\text{min}} := k(1,0,\dots,0)$ and $k_{\max} := \max\{k(\mu_0,\dots,\mu_n) : \mu_0 \neq 0\}$. If $k_{\min} = \infty$, this means $w = 0$, and then compatibility ensures that (i) and (ii) are satisfied. So we may assume $k_{\min} < \infty$. For $i < \omega$, define:
    \begin{itemize}
        \item $w_i := 0$ if $i < k_{\min}$ or $i > k_{\max}$. 
        \item $w_i := (\lambda(\mu_0,\dots,\mu_n) - \sum_{j=1}^n \mu_j v_{j,i})/\mu_0$ if $k_{\min} \leq i \leq k_{\max}$ and $i = k(\mu_0,\dots,\mu_n)$ with $\mu_0 \neq 0$. 
        \item $w_i := -(\sum_{j=1}^n \mu_jv_{j,i})/\mu_0$ if $k_{\min} \leq i \leq k_{\max}$ and $i < k(\mu_0,\dots,\mu_n)$ with $\mu_0 \neq 0$.
    \end{itemize}
    Let $w := \sum_{i<\omega} w_i e_i$. We claim that this works. 

    We first need to check that this is well-defined, i.e., that for each $i < \omega$ the conditions given above plus compatibility are consistent and admit a unique value $w_i \in \F_p$. So let $k_{\min} \leq i \leq k_{\max}$, and suppose we have $\bar{\mu},\bar{\rho} \in \F_p^{n+1}$ with $\mu_0, \rho_0 \neq 0$ such that $i = k(\mu_0,\dots,\mu_n) = k(\rho_0,\dots,\rho_n)$. 

    Assume first that $k(\mu_0,\dots,\mu_n) < k(0,\rho_1 - \frac{\rho_0\mu_1}{\mu_0},\dots,\rho_n - \frac{\rho_0\mu_n}{\mu_0})$. By \thref{technical-coherence}, we have $\lambda(\rho_0,\dots,\rho_n) = \frac{\rho_0}{\mu_0}\lambda(\mu_0,\dots,\mu_n)$. Thus, applying \thref{some-other-condition}, we have
    \begin{equation*}
        \frac{\lambda(\rho_0,\dots,\rho_n) - \sum_{j=1}^n \rho_j v_{j,i}}{\rho_0} = \frac{\lambda(\mu_0,\dots,\mu_n) - \sum_{j=1}^n \mu_j v_{j,i}}{\mu_0},
    \end{equation*}
    as required.
    
    Now assume $k(\mu_0,\dots,\mu_n) = k(0,\rho_1 - \frac{\rho_0\mu_1}{\mu_0},\dots,\rho_n - \frac{\rho_0\mu_n}{\mu_0})$. By \thref{technical-coherence},
    \begin{gather*}
        \frac{\lambda(\rho_0,\dots,\rho_n) - \sum_{j=1}^n \rho_j v_{j,i}}{\rho_0} \\
        = \frac{1}{\mu_0}\lambda(\mu_0,\dots,\mu_n) + \frac{1}{\rho_0}\bigg(\lambda\bigg(0,\rho_1 - \frac{\rho_0\mu_1}{\mu_0},\dots,\rho_n - \frac{\rho_0\mu_n}{\mu_0}\bigg) - \sum_{j=1}^n \rho_j v_{j,i}\bigg),
    \end{gather*}
    which after simplifying equals $(\lambda(\mu_0,\dots,\mu_n) - \sum_{j=1}^n \mu_j v_{j,i})/\mu_0$, as required.

    Now suppose that $\bar{\mu},\bar{\rho} \in \F_p^{n+1}$ are such that $\mu_0,\rho_0 \neq 0$ and moreover $i <k(\mu_0,\dots,\mu_n),k(\rho_0,\dots,\rho_n)$. By choice, $w_i = -(\sum_{j=1}^n \mu_j v_{j,i})/\mu_0$. Thus, we have
    \begin{align*}
        \rho_0 w_i + \sum_{j=1}^n \rho_j v_{j,i} 
        = \sum_{j=1}^n \bigg(\rho_j - \frac{\rho_0\mu_j}{\mu_0}\bigg)v_{j,i}.
    \end{align*}
    However, by the proof of \thref{technical-coherence},
    \begin{equation*}
        k\bigg(0, \rho_1 - \frac{\rho_0 \mu_1}{\mu_0}, \dots, \rho_n - \frac{\rho_0\mu_n}{\mu_0}\bigg) \geq k(\mu_0,\dots,\mu_n) > i.
    \end{equation*}
    Hence, $\rho_0 w_i + \sum_{j=1}^n \rho_j v_{j,i} = 0$, and thus $w_i = -(\sum_{j=1}^n \rho_j v_{j,i})/\rho_0$, as required.

    Finally, suppose that $\bar{\mu},\bar{\rho} \in \F_p^{n+1}$ are such that $\mu_0,\rho_0 \neq 0$, and $k(\rho_0,\dots,\rho_n) = i < k(\mu_0,\dots,\mu_n)$. Since $(\rho_0,\dots,\rho_n) = \frac{\rho_0}{\mu_0}(\mu_0,\dots,\mu_n) + (0,\rho_1 - \frac{\rho_0\mu_1}{\mu_0},\dots, \rho_n - \frac{\rho_0\mu_n}{\mu_0})$, our assumption gives us that 
    \begin{align*}
        \lambda(\rho_0,\dots,\rho_n) &= \lambda\bigg(0,\rho_1 - \frac{\rho_0\mu_1}{\mu_0},\dots, \rho_n - \frac{\rho_0\mu_n}{\mu_0}\bigg) \\
        &= \sum_{j=1}^n\bigg(\rho_j -\frac{\rho_0\mu_j}{\mu_0}\bigg)v_{j,i},
    \end{align*}
    which entails that
    \begin{equation*}
        \frac{\lambda(\rho_0,\dots,\rho_n) - \sum_{j=1}^n \rho_j v_{j,i}}{\rho_0} = - \frac{\sum_{j=1}^n \mu_j v_{j,i}}{\mu_0}.
    \end{equation*}
    Therefore, $w \in \F_p^{(\omega)}$ is well-defined.

    We now need to check that conditions (i) and (ii) hold. So let $\mu_0,\dots,\mu_n \in \F_p^{n+1}$. If $\mu_0 = 0$, there's nothing to do. So suppose $\mu_0 \neq 0$. For $i < k(\bar{\mu})$, either $i < k_{\min}$, in which case $w_i = 0$, or $k_{\min} \leq i < k(\bar{\mu})$, in which case $\mu_0 w_i + \sum_{j=1}^n \mu_jv_{j,i} = 0$ by construction. Moreover, $\mu_0 w_{k(\bar{\mu})} + \sum_{j=1}^n \mu_j v_{j,i} = \lambda(\bar{\mu})$ also by construction. Therefore $\F_p^{(\omega)} \models L_{\lambda(\bar{\mu})}(\mu_0 w + \sum_{j=1}^n \mu_j v_j) \wedge \text{fnz}(\mu_0 w + \sum_{j=1}^n \mu_jv_j) = k(\bar{\mu})$. 
\end{proof}
\begin{proposition}
    $T_{\textnormal{GS}}$ admits QE in $\mathcal{L}'$.
\end{proposition}
\begin{proof}
    Let $M,N\models T_{\text{GS}}$ and $A$ be a common finitely generated substructure of $M$ and $N$. Let $\chi(x,\bar{y})$ be a quantifier-free $\mathcal{L}'$-formula, and let $\bar{a} \in A^{\size{y}}$. Assume that $M \models \exists x \: \chi(x,\bar{a})$. If $x$ is a variable in the value sort, then $N \models \exists x \: \chi(x,\bar{a})$ follows immediately from QE for discrete linear orders with endpoints in the language $\{<,s,0,\infty\}$. 

    So we may assume $x$ is of the vector sort. Let $v_1,\dots,v_n \in M$ be an $\F_p$-basis of $V(A)$, and let $w \in M$ be a realisation of $\chi(x,\bar{a})$. First, by QE for discrete linear orders with endpoints, we can find witnesses in $\Gamma(N)$ of the elements of $\Gamma(M)$ witnessing the truth of $\chi(w,\bar{a})$ in such a way that the linear assignment induced by $\{w,v_1,\dots,v_n\}$ is still a linear assignment with values in $\Gamma(N)$ which is compatible with $\{v_1,\dots,v_n\}$. By $(\P)$, there exists some $w' \in N$ realising this assignment. Therefore, $N \models \chi(w',\bar{a})$. 
\end{proof}
\begin{theorem}\thlabel{nip-for-linear-green-sanders}
    $T_{\textnormal{GS}}$ is $\NIP$.
\end{theorem}
\begin{proof}
    By QE and stability of $\text{Th}_{\mathcal{L}_{\F_p\text{-vect}}}(\F_p^{(\omega)})$, it suffices to check that each of the ``new'' atomic relations is NIP. It is clear that the totally ordered discrete set $(\Gamma,<, s, 0, \infty)$ is $\NIP$.  It is also easy to check that $\text{fnz}$ is $\NIP$. For the $L_\lambda$'s, it is enough to check for $L_1$ (the proof for other indices is the same). 
    
    Now, if $L_1(x+y)$ has $\IP$, then in particular we can find some $(v_i)_{i<4}$ and $(w_S)_{S \subseteq [4]}$ in $\F_p^{(\omega)}$ witnessing $4$-IP with $A_{\text{GS}}$. As these are finitely many and they all have finite support, there is some $n < \omega$ and copies $(v'_i)_{i<4}$ and $(w'_S)_{S \subseteq [4]}$ of these vectors in $\F_p^n$ obtained by forgetting the zeroes after the $n$th coordinate. In particular, these vectors will witness 4-IP for the linear Green-Sanders $p$-example of dimension $n$, contradicting \cite[Theorem 2.2]{gladkova2024conjecture}. 
\end{proof}
Terry and Wolf's proof in \cite[Example 4]{terry2019stable} can also be suitably modified to show that $T_{\textnormal{GS}}$ is unstable.
\section{Ternary classification of the quadratic Green-Sanders example}
We still work with $\F_p^{(\omega)}$ for a fixed $p > 2$. We follow Granger \cite[ch. 8]{granger1999stability}: Viewing $\F_p^{(\omega)}$ as an (infinite-dimensional) $\bar{\F}_p$-vector space, fix $\beta \colon \F_p^{(\omega)} \times \F_p^{(\omega)} \to \bar{\F}_p$ a non-degenerate symmetric $\bar{\F}_p$-bilinear form. By \cite[Theorem 8.1.7]{granger1999stability}, there is an $\F_p$-basis $(e_i)_{i < \omega}$ of $\bar{\F}_p$ which makes its theory in a suitable language simple. With this fixed basis, for each $i < \omega$, define $\beta_i(x,y) := \lambda_i$, where $\beta(x,y) = \sum_{i < \omega} \lambda_i e_i$. By \cite[Lemma 8.1.3]{granger1999stability}, each map $\beta_i \colon \F_p^{(\omega)} \times \F_p^{(\omega)} \to \F_p$ is a non-degenerate symmetric $\F_p$-bilinear form. Moreover, Granger shows that these $\beta_i$'s satisfy the following extension property.
\begin{enumerate}[$(\dagger_0)$]
    \item For any $\F_p$-linearly independent $v_0,\dots,v_{n-1} \in \F_p^{(\omega)}$ and any $k \times n$-matrix $(\lambda_{ij})_{i < k,j<n}$ in $\F_p$, there exists some $w \in \F_p^{(\omega)}$ such that $\beta_i(w,v_j) = \lambda_{ij}$ for all $i < k$ and $j < n$. 
\end{enumerate}
We make the following observation which yields a stronger extension property. 
\begin{lemma}
    Any sequence of $\F_p$-bilinear forms $(\beta_i)_{i < \omega}$ on $\F_p^{(\omega)}$ satisfying $(\dagger_0)$ also satisfies:
    \begin{enumerate}
        \item[$(\dagger)$] For any $\F_p$-linearly independent $v_0,\dots,v_{n-1} \in \F_p^{(\omega)}$, any $k\times n$-matrix $(\lambda_{ij})_{i < k, j < n}$ in $\F_p$, and any sequence $(\mu_i)_{i < k}$ in $\F_p$, there is $w \in \F_p^{(\omega)}$ such that: 
        \begin{itemize}
            \item $\beta_i(w,w) = \mu_i$ for all $i < k$. 
            \item $\beta_i(w,v_j) = \lambda_{ij}$ for all $i < k$ and $j < n$. 
        \end{itemize}
    \end{enumerate}
\end{lemma}
\begin{proof}
    Let us first observe that it suffices to prove this for $\mu_i = 0$ for all $i < k$. Indeed, say we have $(\dagger)$ in this special case. Then we can find some $u \in \F_p^{(\omega)}$ such that:
    \begin{itemize}
        \item $\beta_i(u,v_j) = 0$ for all $i < k$ and $j < n$. 
        \item $\beta_i(u,w) = (\mu_i-q_i(w))/2$ for all $i < k$. 
        \item $\beta_i(u,u) = 0$ for all $i < k$.
    \end{itemize}
    But then, letting $w' := w + u$, we get $\beta_i(w',v_j) = \beta_i(w,v_j)$ for all $i<k$ and $j < n$, and moreover $\beta_i(w',w') = \mu_i$ for all $i < k$, as required. 

    So now we do the case for $\mu_i = 0$ for $i < k$. Let $v_0,\dots,v_{n-1} \in \F_p^{(\omega)}$ and $(\lambda_{ij})_{i<k,j<n}$ be given. Observe first that, via $(\dagger_0)$, we can find some $w_0 \in \F_p^{(\omega)}$ which is $\F_p$-linearly independent from $v_0,\dots,v_{n-1}$ and satisfies $\beta_i(w_0,v_j) = \lambda_{ij}$ for $i <k$ and $j < n$. Applying $(\dagger_0)$ again, we find some $w_1 \in \F_p^{(\omega)}$ which is $\F_p$-linearly independent from $v_0,\dots,v_{n-1},w_0$, and satisfies $\beta_i(w_1,v_j) = \lambda_{ij}$ for $i < k$ and $j < n$ and $\beta_i(w_0,w_1) = 0$ for $i < k$. Continuing, we can find $\F_p$-linearly independent vectors $w_0,\dots,w_{p^k(p-1)} \in \F_p^{(\omega)}$ which are mutually orthogonal with respect to the $\beta_i$'s for $i < k$. 

    By pigeonhole, we can find some vectors $w_0', w'_2,\dots,w'_{p-1} \in \F_p^{(\omega)}$ in this sequence such that $\beta_i(w_\ell',w_\ell') = \beta_i(w'_m,w'_m)$ for all $\ell, m <p$ and $i < k$. Let
    \begin{equation*}
        w' := \sum_{i=0}^{\frac{p-1}{2}-1} (p-1)w_i' + \sum_{j=\frac{p-1}{2}}^{p-1} w'_j.
    \end{equation*}
    Then, by bilinearity, we obtain $\beta_i(w',v_j) = \lambda_{ij}$ and $\beta_i(w',w') = 0$ for all $i < k$ and $j<n$, as required. 
\end{proof}
Let now $\mathcal{L}^\times := \mathcal{L}_{\F_p\text{-vect}} \cup \{A_{\textnormal{QGS}}(x)\}$, where $A_{\text{QGS}}$ is a predicate symbol. We interpret $\F_p^{(\omega)}$ as an $\mathcal{L}^\times$-structure by declaring $\F_p^{(\omega)} \models A_{\textnormal{QGS}}(v)$ iff there is $L < \omega$ such that $\beta_i(v,v) = 0$ for all $i < L$ and $\beta_L(v,v) = 1$. 
From now on, let us write $T_{\textnormal{QGS}} := \text{Th}_{\mathcal{L}^\times}(\F_p^{(\omega)})$. In this section, we will show that there is a formula which is $\FOP_2$ and $\NIP_2$, and that the theory $T_{\textnormal{QGS}}$ is $\SOP(2)$. 

The following observation adapts a result from \cite{terry2021higher}.
\begin{proposition}
    In $T_{\textnormal{QGS}}$, the formula $\phi(x,y,z) := A_{\textnormal{QGS}}(x+y+z)$ has $\FOP_2$. 
\end{proposition}
\begin{proof}
    Fix $k$. Pick $\F_p$-linearly independent $w_0,\dots,w_{k-1} \in \F_p^{(\omega)}$ such that, for all $\ell < k+1$, we have
    \begin{equation*}
        \beta_\ell(w_i,w_i) = \begin{cases}
            1 &\text{if } \ell = i,i+1\\
            0 &\text{otherwise}.
        \end{cases}
    \end{equation*}
    By $k$ applications of $(\dagger)$, we can find $\F_p$-linearly independent $u_0,\dots,u_{k-1} \in \F_p^{(\omega)}$ such that $\beta_\ell(u_i,u_i) = \beta_\ell(u_i,w_j) = 0$ for all $\ell < k+1$ and $i,j < k$.

    Finally, for each $f \colon [k] \to [k]$, we can apply $(\dagger)$ again to find some $v_f \in \F_p^{(\omega)}$ such that, for all $\ell < k+1$ and $i,j < k$,
    \begin{equation*}
        \beta_\ell(v_f,v_f) = \beta_\ell(w_j,v_f) = 0, \quad \beta_\ell(u_i,v_f) = \begin{cases}
            (p-1)/2 &\text{if } \ell = f(i), \\
            0 &\text{otherwise.}
        \end{cases}
    \end{equation*}
    We now claim that $(u_i)_{i < k}$, $(w_i)_{i <k}$, and $(v_f)_{f \colon [k] \to [k]}$ witness $k$-$\FOP_2$ with the formula $A_{\textnormal{QGS}}(x+y+z)$. A quick calculation and several cancellations show that, for $\ell < k+1$,
    \begin{equation*}
        \beta_\ell(u_i+w_j+v_f, u_i + w_j + v_f) = 2\beta_\ell(u_i,v_f) + \beta_\ell(w_j,w_j).
    \end{equation*}
    Pick now a function $f \colon [k] \to [k]$ and $i,j < k$. 

    Assume first that $j < f(i)$. If $\ell < j$, then $\beta_\ell(w_j,w_j) = \beta_\ell(u_i,v_f) = 0$. If $\ell = j$, then we still have $\beta_\ell(u_i,v_f) = 0$, but this time $\beta_\ell(w_j,w_j) = 1$. This shows that $\F_p^{(\omega)} \models A_{\text{QGS}}(u_i+w_j+v_f)$. 

    Suppose now that $j = f(i)$. If $\ell < f(i)$, then $\beta_\ell(w_j,w_j) = \beta_\ell(v_f,u_i) = 0$. Now let $\ell = j$. Then we have that $\beta_\ell(u_i,v_f) = (p-1)/2$ and $\beta_\ell(w_j,w_j) = 1$, so that $\beta_\ell(u_i + w_j + v_f, u_i + w_j + v_f) = 0$. But then $\beta_{\ell+1}(u_i,v_f) = 0$ and $\beta_{\ell+1}(w_j,w_j) = 1$ (observe that $j < k+1$). Hence, $\F_p^{(\omega)} \models A_{\text{QGS}}(u_i + w_j + v_f)$. 

    Finally, suppose that $j > f(i)$. If $\ell < f(i)$, then we once again have that $\beta_\ell(w_j,w_j) = \beta_\ell(u_i,v_f) = 0$. Now let $\ell= f(i)$. Then $\beta_\ell(u_i,v_f) = (p-1)/2$ and $\beta_\ell(w_j,w_j) = 0$, so that $\beta_\ell(u_i + w_j + v_f, u_i + w_j + v_f) = p-1$ and hence it follows that $\F_p^{(\omega)} \models \neg A_{\text{QGS}}(u_i + w_j + v_f)$.

    We have thus show that, for all $f \colon [k] \to [k]$ and $i,j < k$, 
    \begin{equation*}
        \F_p^{(\omega)} \models A_{\text{QGS}}(u_i+w_j+v_f) \iff j\leq f(i).
    \end{equation*}
    As $k$ was arbitrary, this completes the proof.
\end{proof}
It is also possible to use a similar strategy as above and adapt Gladkova's proof of finite $\text{VC}_2$-dimension for the original quadratic Green-Sanders example to show that the formula $A_{\textnormal{QGS}}(x+y+z)$ is $\NIP_2$. Here, however, we will give a different proof, which conceptually reduces the $\NIP_2$ness of the quadratic Green-Sanders predicate to the $\NIP$ness of the linear one (cf., \thref{nip-for-linear-green-sanders})
\begin{proposition}
    In $T_{\textnormal{QGS}}$, the formula $\phi(x;y,z)$ is $\NIP_2$.
\end{proposition}
\begin{proof}
    We use the Chernikov-Hempel Composition Lemma \cite[Theorem 5.12]{chernikov2021n}. First observe that the choice of $\F_p$-basis for $\bar{\F}_p$ induces a unique linear isomorphism $\bar{\F}_p \to \F_p^{(\omega)}$. We can use this isomorphism to lift $\beta$ to a map $\beta^* \colon \F_p^{(\omega)} \times \F_p^{(\omega)} \to \F_p^{(\omega)}$, and notice that the chosen $\F_p$-basis for $\bar{\F}_p$ also induces one for $\F_p^{(\omega)}$. 
    
    Now let $\mathcal{L}^* := \mathcal{L}' \cup \{\beta\}$ and $M^*$ be the $\mathcal{L}^*$-expansion of $\F_p^{(\omega)}$ (see \S1), which interprets the binary function symbol $\beta$ as the bilinear form $\beta^*$ obtained above. As $T_{\textnormal{GS}}$ is $\NIP$ (\thref{nip-for-linear-green-sanders}), the formula 
    \begin{equation*}
        L_1(\beta(x,x) + \beta(y,y) + \beta(z,z) + 2\beta(x,y) + 2\beta(x,z) + 2\beta(y,z))
    \end{equation*}
    is $\NIP_2$ by the Chernikov-Hempel Composition Lemma. Since, over $\F_p^{(\omega)}$, this is equivalent to $A_{\textnormal{QGS}}(x+y+z)$, it follows that $\phi(x;y,z)$ is $\NIP_2$. 
\end{proof}

To prove $\SOP(2)$, and for the remainder of this section, we assume $p \geq 5$ for convenience; the proofs can be extended to $p \geq 3$, but the formulas one uses are more convoluted and less conceptually straightforward.
\begin{notation}
    From now on, if $v,w \in \F_p^{(\omega)}$, we write $\iota(v,w)$ for the least $\ell < \omega$ such that $\beta_\ell(v,w) \neq 0$, or $0$ otherwise.
\end{notation}
We first need to make the following observation:
\begin{remark}
    Define the formula
    \begin{equation*}
        \psi(x,y) := \bigwedge_{\mu \in \F_p} A_{\textnormal{QGS}}(x+\mu y).
    \end{equation*}
    Then, for any $v,w \in \F_p^{(\omega)}$, we have that $\F_p^{(\omega)} \models \psi(v,w)$ iff $\F_p^{(\omega)} \models A_{\text{QGS}}(v)$ and $\iota(v,v) < \iota(w,w),\iota(v,w)$. (In particular, this implies $\iota(v,v) < \infty$.)
\end{remark}
\begin{remark}
    Define the formula 
    \begin{equation*}
        \tau(z,x,y) := \bigwedge_{\lambda,\mu \in \F_p} A_{\textnormal{QGS}}(\lambda x + \mu y + z).
    \end{equation*}
    Then, for any $u,v,w \in \F_p^{(\omega)}$, we have $\F_p^{(\omega)} \models \tau(u,v,w)$ iff $\F_p^{(\omega)} \models A_{\text{QGS}}(u)$ and $\iota(u,u) < \iota(v,v),\iota(w,w),\iota(v,w),\iota(u,v),\iota(u,w)$.
\end{remark}
\begin{lemma}\thlabel{formula-for-sop2}
    There is an $\mathcal{L}^\times$-formula $\theta(z,x,y)$ without parameters such that, for all $u,v,w \in \F_p^{(\omega)}$, we have $\F_p^{(\omega)} \models \theta(u,v,w)$ iff $\{u,v,w\}$ is $\F_p$-linearly independent, $\F_p^{(\omega)} \models A_{\textnormal{QGS}}(u)$, and $\iota(u,u) < k < \iota(v,w),\iota(v,v),\iota(w,w)$ for some $k < \omega$.
\end{lemma}
\begin{proof}
    Let us define the formula
    \begin{equation*}
        \theta(z,x,y) := \text{``} \{x,y,z\} \text{ is } \F_p\text{-linearly independent''} \wedge \exists w (\psi(z,w) \wedge \tau(w,x,y)).
    \end{equation*}
    We claim that this formula works.

    ($\Rightarrow$) Suppose that $u,v,w \models \theta(z,x,y)$. Then $\{u,v,w\}$ is $\F_p$-linearly independent and there is some $t \in \F_p^{(\omega)}$ such that $\F_p^{(\omega)} \models \psi(u,t) \wedge \tau(t,v,w)$. In particular, we get $\F_p^{(\omega)} \models A_{\text{QGS}}(u)$ and $\iota(u,u) < \iota(t,t)$ from the first formula, and $\F_p^{(\omega)} \models A_{\text{QGS}}(t)$ and $\iota(t,t) < \iota(v,v),\iota(w,w),\iota(v,w)$ from the second. So we may set $k := \iota(t,t) < \infty$.

    ($\Leftarrow$) Let $u,v,w \in \F_p^{(\omega)}$ be $\F_p$-linearly independent with $\F_p^{(\omega)} \models A_{\text{QGS}}(u)$. Suppose there is some $k < \omega$ such that $\iota(u,u) = k$ and $k+1< \iota(v,v),\iota(v,w),\iota(w,w)$. By Granger's $(\dagger)$, we can choose some $t \in \F_p^{(\omega)}$ such that:
    \begin{itemize}
        \item $\beta_\ell(t,t) = \beta_\ell(u,t) = 0$ for all $\ell \leq k$ and $\beta_{k+1}(t,t) = \beta_{k+1}(u,t) = 1$. 
        \item $\beta_\ell(t,v) = \beta_\ell(t,w) = 0$ for all $\ell \leq k+1$. 
    \end{itemize}
    It is clear from this choice that $\F_p^{(\omega)} \models A_{\text{QGS}}(t)$, $\iota(u,u) < \iota(t,t),\iota(u,t)$ (and thus $\F_p^{(\omega)} \models \psi(u,t)$), and also $\F_p^{(\omega)} \models \tau(t,v,w)$. Therefore, $\F_p^{(\omega)} \models \theta(u,v,w)$.
\end{proof}
\begin{proposition}
    $T_{\textnormal{QGS}}$ has $\SOP(2)$.
\end{proposition}
\begin{proof}
    Let $\theta(x,y,z)$ be the formula from the previous lemma. Fix $n < \omega$ and an ordering $<$ on $n \times n$. Choose $\F_p$-linearly independent $v_0,\dots,v_{n-1}, w_0,\dots,w_{n-1}$ in $\F_p^{(\omega)}$ such that, enumerating the set of pairs according to $<$ by $\bar{u}_1,\dots,\bar{u}_{n^2}$, where $\bar{u}_j = (v_{i_j},w_{i_j})$, we have $\iota(v_{i_j},w_{i_j}) = 2(j+1)$ for each $1 \leq j \leq n^2$, and $\iota(v_i,v_i) = \iota(w_i,w_i) = 2n^2 + 3$ for all $1 \leq i \leq n$. We claim that
    \begin{equation*}
        \theta(\F_p^{(\omega)}; v_i,w_j) \subseteq \theta(\F_p^{(\omega)};v_\ell,w_m) \iff (i,j) \leq (k,\ell).
    \end{equation*}

    Suppose first that $t \models \theta(x,v_i,w_j)$. In particular, by \thref{formula-for-sop2}, there exists some $k$ such that $\iota(t,t) < k < \iota(v_i,w_j)$. As $\iota(v_i,w_j) < \iota(v_\ell,w_m)$, the same $k$ witnesses that $t \models \theta(x,v_\ell,w_m)$. Hence, $\F_p^{(\omega)} \models \forall x (\theta(x,v_i,w_j) \to \theta(x,v_\ell,w_m))$. 

    On the other hand, by $(\dagger)$, we may choose some $t \in \F_p^{(\omega)}$ which is $\F_p$-linearly independent from $v_i,w_j,v_\ell,w_m$ such that $\beta_\ell(t,t) = 0$ for every $\ell < \iota(v_i,w_j)$ and $\beta_{\iota(v_i,w_j)}(t,t) = 1$. This means that $\F_p^{(\omega)} \models \theta(t,v_\ell,w_m) \wedge \neg \theta(t,v_i,w_j)$, and thus we get $\F_p^{(\omega)} \models \exists x (\theta(x,v_\ell,w_m) \wedge \neg \theta(x,v_i,w_j))$. This concludes the proof.
\end{proof}

\section{The failure of the local dichotomy}
The aim of this section is to show that $T_{\textnormal{QGS}}$ refutes a local analogue of Shelah's dichotomy, as no Boolean combination of instances of $\phi(x;y,z) = A_{\text{QGS}}(x+y+z)$ exhibits $\SOP(2)$ in $T_{\textnormal{QGS}}$, even though $\phi(x;y,z)$ is $\FOP_2$ and $\NIP_2$. 

Let us first note that it is enough to show that no Boolean combination of instances of $\phi(x;y,z)$ has $\SOP$:
\begin{fact}[\protect{cf. \cite[Proposition 5.4.7(c)]{abd2025thesis}}]
    Let $T$ be a complete $\mathcal{L}$-theory and $M \models T$. Fix $k \geq 2$. If $\psi(\bar{x};\bar{y},\bar{z})$ has $k$-$\SOP(2)$, then there is some tuple $\bar{b}$ in $M$ such that the formula $\theta(\bar{x},\bar{z}) := \psi(\bar{x};\bar{b},\bar{z})$ has $k$-$\SOP$. 
\end{fact}
Now, as $T_{\text{QGS}}$ does not admit QE in $\mathcal{L}^\times$, and we are not adding the bilinear forms to the language, other models of the theory might behave somewhat wildly. One way to ensure that our argument works inside the $\mathcal{L}^\times$-structure $\F_p^{(\omega)}$ is to employ an adequate finitary notion of indiscernibility, which can be found, e.g., in \cite{malliaris2014regularity}.
\begin{definition}
    Let $T$ be a complete $\mathcal{L}$-theory. Let $\Delta$ be a set of $\mathcal{L}$-formulas (possibly with parameters), and let $(\bar{a}_i)_{i \in I}$ be a sequence in some model $M \models T$. 
    \begin{enumerate}[(i)]
        \item We say $(\bar{a}_i)_{i \in I}$ is \textbf{$\Delta$-indiscernible} if $M \models \phi(\bar{a}_{\bar{i}}) \leftrightarrow \phi(\bar{a}_{\bar{j}})$ for every formula $\phi(\bar{x}) \in \Delta$ and all increasing tuples $\bar{i},\bar{j}$ from $I^{\size{x}}$.
        \item We define $\text{EM-tp}_{\Delta,M}(I) := \{\phi(\bar{x}_0,\dots,\bar{x}_{n-1}) \in \Delta: M\models \phi(\bar{a}_{i_0},\dots,\bar{a}_{i_{n-1}})$ for all $i_0 < \cdots < i_{n-1} \in I\}$.
    \end{enumerate}
\end{definition}
Given a set of formulas $\Delta$ and some $k < \omega$, we write $\Delta_k^{\text{qf}}$ for the subset of quantifier-free formulas in $\Delta$ with $\leq k$ many free variables. (The following can be done in more generality, but this suffices for our purposes.) Iterated applications of Ramsey's theorem give us the following.
\begin{fact}\thlabel{ramsey-fact}
    Let $T$ be a complete $\mathcal{L}$-theory, and $M \models T$. Let $\Delta$ be a set of $\mathcal{L}$-formulas (possibly with parameters) such that $\Delta_k^{\textnormal{qf}}$ is finite, and let $n < \omega$. Then there exists some $N < \omega$ such that, for any sequence $I = (\bar{a}_i)_{i < N}$ of same-length tuples in $M$, there is a $\Delta_k^{\textnormal{qf}}$-indiscernible subsequence $(\bar{b}_i)_{i < n}$ such that $(\bar{b}_i)_{i < n} \models \textnormal{EM-tp}_{\Delta_k^{\textnormal{qf}},M}(I)$.
\end{fact}
From now on, we let $\Delta$ be the set of all $\mathcal{L}^\times$-formulas without parameters. As $\mathcal{L}^\times$ is essentially finite-relational, $\Delta^{\text{qf}}_{4k}$ is finite, and thus we can apply the above fact to obtain sufficiently indiscernible sequences inside $\F_p^{(\omega)}$.

First, we need some technical constructions on $\Delta^{\textnormal{qf}}_{4k}$-indiscernible sequences in the $\mathcal{L}^\times$-structure $\F_p^{(\omega)}$. An alternative to the following proof would be to use the kernel of an indiscernible sequence in the stable reduct of $T_{\text{QGS}}$ to $\mathcal{L}_{\F_p\text{-vect}}$, as defined in \cite{adler2005explanation}. The emphasis of the following, direct construction is that we require only a ``small'' amount of indiscernibility.
\begin{lemma} \thlabel{constant-part}
    Let $(\bar{b}^i)_{i<n} = (b^i_0,\dots,b^i_{k-1})_{i<n}$ be a non-constant $\Delta^{\textnormal{qf}}_{4k}$-indiscernible sequence in $\F_p^{(\omega)}$. Then there exist $B^* \subseteq \langle \bar{b}^0 \rangle$ with $\size{B^*} < \size{\bar{b}^0}$ and $L_* \subseteq [k]$ such that:
    \begin{enumerate}[(i)]
        \item The sequence $(\bar{b}^i)_{i<n}$ is $\Delta^{\textnormal{qf}}_{4k-\size{B^*}}$-indiscernible over $B^*$. 
        \item For each $i < n$, the set $B^* \cup \{b_\ell^i : \ell \in L_*\}$ is $\F_p$-linearly independent, and $\bar{b}^i \subseteq \langle B^* \cup \{b_\ell^i : \ell \in L_*\}\rangle$. 
        \item The set $B^* \cup \{b_\ell^1 : \ell \in L_*\} \cup \{b_\ell^2 : \ell \in L_*\}$ is $\F_p$-linearly independent. 
    \end{enumerate}
\end{lemma}
\begin{proof}
    Let $m$ be the size of any maximal $\F_p$-linearly independent subset of $\bar{b}^1$. We build, by induction on $0 \leq i \leq m$, sequence $(B^i)_{i \leq m}$ and $(L_i)_{i \leq m}$ such that:
    \begin{enumerate}[(a)]
        \item For each $i < m$, $B^i \subseteq B^{i+1} \subseteq \langle \bar{b}^1 \rangle$ and $L_{i+1} \subseteq L_i \subseteq [k]$. 
        \item For each $i < m$, $\size{B^{i+1}} \leq \size{B^i} + 1$ and $\size{L_{i+1}} \geq \size{L_i} - 1$.
        \item For each $i < m$, if $d \in B^{i+1} \setminus B^i$, then $d \in \langle b^1_\ell : \ell \in L_i\rangle$. 
        \item For each $i \leq m$, the sequence $(\bar{b}^j)_{j<\omega}$ is $\Delta_{4k-\size{B^i}}^{\text{qf}}$-indiscernible over $B^i$.
        \item For each $i \leq m$, the set $B^i \cup \{b^1_\ell : \ell \in L_i\}$ is $\F_p$-linearly independent, and $\bar{b}^1 \subseteq \langle B^i \cup \{b_\ell^1 : \ell \in L_i\}\rangle$. 
    \end{enumerate}
    For the base case, let $B^0 = \varnothing$ and let $L_0 \subseteq [k]$ be such that $\{b_\ell^1 : \ell \in L_0\}$ is a maximal $\F_p$-linearly independent subset of $\bar{b}^1$. There is nothing else to check here. 

    Suppose now that we have built $(B^j)_{j \leq i}$ and $(L_j)_{j \leq i}$ for some $i < m$. If the set $B^i \cup \{b_\ell^1 : \ell \in L_i\} \cup \{b^2_\ell : \ell \in L_i\}$ is already $\F_p$-linearly independent, then we may set $B^{i+1} := B^i$ and $L_{i+1} := L_i$. Otherwise, by (b) and induction, $\size{B^i} = i$ and $\size{L_i} = \size{L_0} -i$. Write $B^i := \{d_j : j < i\}$, where $d_j \in B^{j+1} \setminus B^j$ for each $j < i$ (using (b) and induction). Then there exist some $\alpha_j \in \F_p$ for $j < i$ and $\delta_\ell,\epsilon_\ell \in \F_p$ for $\ell \in L_i$, not all zero, such that
    \begin{equation}\label{eq:original-comb}
        \sum_{j < i} \alpha_j d_j + \sum_{\ell \in L_i} \delta_\ell b_\ell^1 = \sum_{\ell \in L_i} \epsilon_\ell b_\ell^2.
    \end{equation}
    By (d), the sequence $(\bar{b}^k)_{k < \omega}$ is $\Delta^{\text{qf}}_{4k-i}$-indiscernible over $B^i$, and so
    \begin{equation*}
        \sum_{j < i} \alpha_j d_j + \sum_{\ell \in L_i} \delta_\ell b_\ell^1 = \sum_{\ell \in L_i} \epsilon_\ell b_\ell^3,
    \end{equation*}
    and thus $\sum_{\ell \in L_i} \epsilon_\ell b_\ell^2 = \sum_{\ell \in L_i} \epsilon_\ell b_\ell^3$. Hence, by the $\Delta^{\text{qf}}_{4k}$-indiscernibility of $(\bar{b}^j)_{j < n}$, it follows that $\sum_{\ell \in L_i} \epsilon_\ell b_\ell^j$ takes the same value for all $j < n$. In particular, by substituting in (\ref{eq:original-comb}), we obtain
    \begin{equation} \label{eq:comb}
        \sum_{j<i} \alpha_j d_j + \sum_{\ell \in L_i} (\delta_\ell - \epsilon_\ell)b_\ell^1 = 0.
    \end{equation}
    Now, each $d_j$ belongs to $B^i$ and, by induction hypothesis, the set $B^i \cup\{b_\ell^1 : \ell \in L_i\}$ is $\F_p$-linearly independent by (e). It follows that $\alpha_j = 0$ for all $j < i$ and $\delta_\ell = \epsilon_\ell$ for every $\ell \in L_i$. 
    The $\Delta^{\text{qf}}_{4k}$-indiscernibility of $(\bar{b}^j)_{j < n}$ now implies that $\sum_{\ell \in L_i} \delta_\ell b_\ell^j$ is constant for all $j < n$. Let $d_{i} := \sum_{\ell \in L_i} \delta_\ell b_\ell^1$, choose some arbitrary $\ell_i \in L_i$ such that $\delta_{\ell_i} \neq 0$, and define $L_{i+1} := L_i \setminus \{\ell_i\}$ and $B^{i+1} := B^i \cup \{d_{i}\}$. It is now easy to check that (a)-(e) hold. 

    Consider now $B^m$ and $L_m$. If $L_m = \varnothing$, then $(\bar{b}^j)_{j < n}$ is a constant sequence, contradicting our initial assumption. Hence, $L_m \neq \varnothing$, which implies that there is some $i < m$ such that $B^i = B^m$ and $L_m = L_i$. By construction, this implies that $B^i \cup \{b_\ell^1 : \ell \in L_i\} \cup \{b_\ell^2 : \ell \in L_i\}$ is $\F_p$-linearly independent. We thus complete the proof by setting $B^* := B^m$ ($=B^i$) and $L_* := L_m$ ($=L_i$).  
\end{proof}

\begin{lemma}\thlabel{more-independence}
    Let $(\bar{b}^i)_{i<n} = (b^i_0,\dots,b^i_{k-1})_{i<n}$ be a non-constant $\Delta^{\textnormal{qf}}_{4k}$-indiscernible sequence in $\F_p^{(\omega)}$. Let $B^*$ and $L_*$ be as in \thref{constant-part}. Then, for $i = 0,3$, the set $B^* \cup \{b_\ell^1 : \ell \in L_*\} \cup \{b_\ell^2 : \ell \in L_*\} \cup \{b_\ell^i : \ell \in L_*\}$ is $\F_p$-linearly independent. 
\end{lemma}
\begin{proof}
    Let us first do the argument for $i = 3$. Suppose that the claim fails. So there exist $\alpha_b \in \F_p$ for $b \in B^*$ and $\gamma_{\ell},\delta_{\ell}, \epsilon_{\ell} \in \F_p$ for $\ell \in L_*$, not all zero, such that
    \begin{equation*}
        \sum_{b \in B^*} \alpha_b b + \sum_{\ell \in L_*} \gamma_\ell b^1_\ell + \sum_{\ell \in L_*} \delta_\ell b_\ell^2 = \sum_{\ell \in L_*} \epsilon_\ell b_\ell^3.
    \end{equation*}
    In particular, by our choice of $B^*$ and $L_*$, some $\varepsilon_\ell$ must be nonzero. By the $\Delta^{\textnormal{qf}}_{4k-\size{B^*}}$-indiscernibility over $B^*$ of $(\bar{b}^i)_{i<n}$, it follows that
    \begin{equation*}
        \sum_{b \in B^*} \alpha_b b + \sum_{\ell \in L_*} \gamma_\ell b^1_\ell + \sum_{\ell \in L_*} \delta_\ell b_\ell^2 = \sum_{\ell \in L_*} \epsilon_\ell b_\ell^j
    \end{equation*}
    for any $j \geq 3$, and thus, by $\Delta^{\text{qf}}_{4k}$-indiscernibility again, $\sum_{\ell \in L_*} \epsilon_\ell b_\ell^j$ is constant for all $j < n$.
        
    Now, since $B^* \cup \{b_\ell^1 : \ell \in L_*\}$ is a basis for $\bar{b}^1$ by assumption, we can write the equality $\sum_{\ell \in L_*} \epsilon_\ell b_\ell^1 = \sum_{\ell \in L_*} \epsilon_\ell b_\ell^2$ as an $\F_p$-linear dependence in the set $B^* \cup \{b_\ell^1 : \ell \in L_*\} \cup \{b_\ell^2 : \ell \in L_*\}$, which contradicts our initial choice of $L_*$ and $B^*$. 

    Now, for $i = 0$, assume again that the claim fails. This time, there exist $\alpha_b \in \F_p$ for $b \in B^*$ and $\gamma_\ell,\delta_\ell,\epsilon_\ell \in \F_p$ for $\ell \in L_*$, not all zero, such that
    \begin{equation*}
        \sum_{\ell \in L_*} \epsilon_\ell b_\ell^0 =\sum_{b \in B^*} \alpha_b b + \sum_{\ell \in L_*} \gamma_\ell b^1_\ell + \sum_{\ell \in L_*} \delta_\ell b_\ell^2.
    \end{equation*}
    As before, not all $\epsilon_\ell$ can be zero. By the $\Delta^{\text{qf}}_{4k-\size{B^*}}$-indiscernibility over $B^*$ of $(\bar{b}^i)_{i < n}$, we have 
    \begin{equation*}
        \sum_{\ell \in L_*} \epsilon_\ell b_\ell^0 =\sum_{b \in B^*} \alpha_b b + \sum_{\ell \in L_*} \gamma_\ell b^3_\ell + \sum_{\ell \in L_*} \delta_\ell b_\ell^4,
    \end{equation*}
    and by $\Delta^{\text{qf}}_{4k-\size{B^*}}$-indiscernibility over $B^*$ again, 
    \begin{equation*}
        \sum_{\ell \in L_*} \epsilon_\ell b_\ell^2 =\sum_{b \in B^*} \alpha_b b + \sum_{\ell \in L_*} \gamma_\ell b^3_\ell + \sum_{\ell \in L_*} \delta_\ell b_\ell^4
    \end{equation*}
    Hence, $\sum_{\ell \in L_*} \epsilon_\ell b_\ell^0 = \sum_{\ell \in L_*} \epsilon_\ell b_\ell^1 = \sum_{\ell \in L_*} \epsilon_\ell b_\ell^2$, which allows us to make the same argument as before.
\end{proof}
We will also use a preliminary result in an expansion of $\mathcal{L}^\times$. Define the language $\mathcal{L}^+$ by $\mathcal{L}_{\F_p\text{-vect}} \cup \{Q_\lambda(x) : \lambda \in \F_p\}$, and make $\F_p^{(\omega)}$ into an $\mathcal{L}^+$-structure by declaring $\F^{(\omega)}_p \models Q_\lambda(v)$ iff either $\beta_i(v,v) = 0$ for all $i < \omega$ and $\lambda = 0$, or there is $L < \omega$ such that $\beta_i(v,v) = 0$ for all $i < L$ and $\beta_L(v,v) = \lambda$. The following lemma allows us to replace a conjunction of positive and negative atomic formulas in $\mathcal{L}^\times$ by a positive combination of atomics in $\mathcal{L}^+$ without $Q_0$. This restriction to non-zero coordinates is required, as we aim to use $(\dagger)$ to obtain certain values of the $Q_\lambda$'s, and this is only possible if it is achievable with finitely many bilinear forms.
\begin{lemma}\thlabel{no-zeros}
    Fix $n < \omega$. Let $b_0,\dots,b_{n-1} \in \F_p^{(\omega)}$, $\gamma_0,\dots,\gamma_{n-1} \in \F_p^\times$, and $\epsilon(0),\dots,$ $\epsilon(n-1) \in \{0,1\}$. Set $\theta(x;\bar{b}) := \bigwedge_{i < n} A_{\textnormal{QGS}}(\gamma_ix + b_i)^{\epsilon(i)}$.

    There exist $\rho_i \in \F_p^\times$ for each $i < n$ and some $a \models \theta(x;\bar{b})$ in $\F_p^{(\omega)}$ such that $\F_p^{(\omega)} \models \bigwedge_{i<n}Q_{\rho_i}(\gamma_i a + b_i)$. 
\end{lemma}
\begin{proof}
    Pick any $a^* \models \theta(x;\bar{b}^0)$. If $\F_p^{(\omega)} \models \neg Q_0(\gamma_i a^* + b^0_i)$ for all $i < n$, then we can choose $a := a^*$ and the $\rho_i$'s as they are for $a^*$.

    So assume otherwise. Let $\{b'_0,\dots,b'_{m-1}\}$ be a maximal $\F_p$-linearly independent subset of $\{b_0^0,\dots,b_{n-1}^0\}$, let $\bar{\mu}^0,\dots,\bar{\mu}^{L-1} \in \F_p^{m+1}$ be all those $\bar{\mu}$ such that $\models Q_0(\gamma_{\bar{\mu}}a^* + \sum_{k<m} \mu_k b'_k)$, and let $B := \{\gamma_{\bar{\mu}^j}a^* + \sum_{k<m} \mu_k^jb'_k : j <L\}$. Set 
    \begin{equation*}
        k_{\max} := \max\{\iota(b,b) : b \in \langle a^*,b_0',\dots,b'_{m-1}\rangle \setminus (\langle b'_0,\dots,b'_{m-1}\rangle \cup B)\}.
    \end{equation*}
    For each $b \in \langle a^*,b'_0,\dots,b'_{m-1}\rangle \setminus (\langle b'_0,\dots,b'_{m-1}\rangle \cup B)$, we may pick $\rho_b \in \F_p^\times$ to be unique such that $\models Q_{\rho_b}(b)$.

    Apply Granger's $(\dagger)$ to find a realisation $a \in \F_p^{(\omega)}$ to the following set of conditions:
    \begin{itemize}
        \item $\beta_\ell(x,b'_i) = \beta_\ell(a^*,b'_i)$ for all $i < m$ and $\ell \leq k_{\max}+1$. 
        \item $\beta_\ell(x,x) = \beta_\ell(a^*,a^*)$ for all $\ell \leq k_{\max}$. 
        \item $\beta_{k_{\max}+1}(x,x) = \beta_{k_{\max}+1}(a^*,a^*) + \eta$ for some non-quadratic residue $\eta \in \F_p^\times$.
    \end{itemize}
    Clearly, for any $\gamma a^* + b \in \langle a^*,b'_0,\dots,b'_{n-1}\rangle \setminus B$ with $\gamma \neq 0$, we still have that $\models Q_{\gamma a^* + b}(\gamma a + b)$. Moreover, for any $\ell < L$, we have
    \begin{equation*}
        \beta_{k_{\max} + 1}(\gamma_{\bar{\mu}^\ell}a + \sum_{k<m} \mu_k^\ell b'_k, \gamma_{\bar{\mu}^\ell}a + \sum_{k<m} \mu_k^\ell b'_k) = \gamma_{\bar{\mu}^\ell}^2 \eta \neq 0,1.
    \end{equation*}
    So we set $\rho_{\bar{\mu}^\ell} := \gamma_{\bar{\mu}^\ell}^2 \eta$. Then $a$ is as required.
\end{proof}
Finally, it will also be useful to adapt some of the terminology from \S3 to this quadratic context. A more axiomatic treatment of these objects, closely following the development of \S3, will likely be relevant towards finding the appropriate language expansion with quantifier elimination of the structure we consider here, but we will not explore this further.
\begin{example}[cf. \ref{rem:induced-assignment}]\thlabel{quadratic-assignments}
    Fix $\F_p$-linearly independent vectors $v_0,v_1,\dots,v_n \in \F_p^{(\omega)}$. This time, we want to capture the information coming from the bilinear forms. For each $\bar{\mu},\bar{\nu} \in \F_p^{n+1}$, let $\lambda(\bar{\mu};\bar{\nu})$ be the unique $\lambda \in \F_p$ such that 
    \begin{equation*}
        \F_p^{(\omega)} \models Q_\lambda(\mu_0w + \sum_{i=1}^n \mu_i v_i, \nu_0w + \sum_{i=1}^n \nu_iv_i)
    \end{equation*}
    (as an $\mathcal{L}^+$-structure), and let 
    \begin{equation*}
        k(\bar{\mu};\bar{\nu}) := \iota(\mu_0 w + \sum_{i=1}^n \mu_iv_i, \nu_0w + \sum_{i=1}^n \nu_iv_i)
    \end{equation*}
    (see \S4). 
\end{example}
\begin{definition}[cf. \ref{def:linear-assignment}]
    Fix $n < \omega$. We call a $p^{2(n+1)}$-tuple $(\lambda(\bar{\mu};\bar{\nu}),k(\bar{\mu};\bar{\nu}))_{\bar{\mu},\bar{\nu}\in\F_p^{n+1}}$ with $\lambda(\bar{\mu};\bar{\nu}) \in \F_p$ and $k(\bar{\mu};\bar{\nu}) \in \omega \cup \{\infty\}$ a \textbf{quadratic ($n$-)assignment}. 
\end{definition}
While a full quantifier elimination proof in an expanded language will require the clarification of the notion of ``coherence'' for quadratic assignments, we do not need it here, and so we omit it. Coherence is meant to ensure that certain assignments can be ``realised'' by vectors in $\F_p^{(\omega)}$. But our construction of the relevant assignment in the upcoming proof will make clear that such an assignment is indeed ``realisable'' in this sense, and thus we omit the more technical development of coherence.

As before, given $\F_p$-linearly independent vectors $v_0,\dots,v_{n+1} \in \F_p^{(\omega)}$, we call the assignment $(\lambda(\bar{\mu};\bar{\nu}),k(\bar{\mu};\bar{\nu}))_{\bar{\mu},\bar{\nu} \in \F_p^{n+1}}$ from \thref{quadratic-assignments} the \textbf{quadratic assignment induced by $\{v_0,v_1,\dots,v_n\}$}.
\begin{definition}[cf. \ref{def:compatible-assignment}]
    Let $v_1,\dots,v_n \in \F_p^{(\omega)}$ be $\F_p$-linearly independent vectors. We say a quadratic $(n+1)$-assignment $(\lambda_i,k_i)_{i < p^{n+1}}$ is \textbf{compatible with} $\{v_1,\dots,v_n\}$ if its restriction to tuples $(\bar{\mu};\bar{\nu}) \in \F_p^{2(n+1)}$ with $\mu_0 = \nu_0 = 0$ is precisely the quadratic $n$-assignment induced by $\{v_1,\dots,v_n\}$.
\end{definition}
This is not exactly the analogue of compatibility for linear assignments (Definition \ref{def:compatible-assignment}), since the coherence condition is missing. We favour the use of the same term to avoid unnecessarily complicating the terminology further.
\begin{theorem}
    In $T_{\textnormal{QGS}}$, no Boolean combination $\psi(x;\bar{y})$ of instances of the formula $\phi(x;y,z) := A_{\textnormal{QGS}}(x + y + z)$ has $\SOP$. 
\end{theorem}
\begin{proof}
    We will prove a slightly more general result allowing for the variable $x$ to have scalar coefficients from $\F_p$. So say we have such a quantifier-free formula $\psi(x;\bar{b})$ in $\mathcal{L}^\times$, which we may write in disjunctive normal form as
    \begin{equation*}
        \bigvee_{h<K} \bigwedge_{t<m_h} A_{\textnormal{QGS}}(\gamma_{h,t}x + b_{h,t})^{\epsilon(h,t)}.
    \end{equation*}
    
    We may assume no disjunct implies any other.

    Assume, for contradiction, that $\psi(x;\bar{b})$ has $\SOP$. Then every finite instance of this property is witnessed in $\F_p^{(\omega)}$. So, for a sufficiently large $n$, we find a witness of $N$-$\SOP$ in $\F_p^{(\omega)}$, say $(\bar{a}_i)_{i<N}$, and extract via \thref{ramsey-fact} an $\Delta^{\text{qf}}_{4k}$-indiscernible subsequence $(\bar{b}_i)_{i < n} = (b_{h,0}^i \dots b_{h,m_h-1}^i)_{h<K,i < n}$ realising the appropriate EM-type. Observe that this sequence cannot be constant. We may assume that $\bar{b}^0 = \bar{b}$.
    
    Let $k_{\max} := \size{\langle \bar{b} \rangle}$. As there exist $<(p^{k_{\max}})^{\size{\bar{b}}}$ possibilities for assigning the values of all the bilinear forms involving elements of $\bar{b}^i$ for each $i < n$ up to $k_{\max}$, we can apply Ramsey's Theorem to extract a sufficiently long subsequence $(\bar{b}'^i)_{i < n_0}$ of $(\bar{b}^i)_{i < n}$ such that $\beta_\ell(b'^i_h, b'^i_g) = \beta_\ell(b'^j_h,b'^j_g)$ for all $\ell \leq k_{\max}$, $i,j < n_0$, and $b_g,b_h \in \bar{b}$. Without loss of generality, we assume $n = n_0$ and $(\bar{b}^i)_{i < n}$ itself is such a sequence. 

    By assumption, $(\bar{b}^i)_{i < n}$ witnesses the corresponding finitary instance of $\SOP$ for $\psi(x;\bar{y})$. Let $a \models \psi(x;\bar{b}^2) \wedge \neg \psi(x;\bar{b}^1)$. Passing to the language $\mathcal{L}^\times$ and using \thref{no-zeros}, we can find some $\bar{\lambda}_h,\bar{\mu}_{h'} \in (\F_p^\times)^m$ such that, up to replacing $a$:
    \begin{itemize}
        \item $\lambda_{h,t} = \mu_{h',t'}$ for all $(h,t),(h',t')$ such that $b_{h,t} = b_{h',t'}$.
        \item $\bigwedge_{t<m_h} Q_{\lambda_{h,t}}(\gamma_{h,t}x+b_{h,t}) \vdash \psi(x;\bar{b})$.
        \item $\bigwedge_{t<m_{h'}} Q_{\mu_{h',t}}(\gamma_{h',t}x+b_{h',t}) \vdash \neg \psi(x;\bar{b})$.
        \item $a \models \bigwedge_{t<m_h} Q_{\lambda_{h,t}}(\gamma_{h,t}x+b_{h,t}^2) \wedge \bigwedge_{t<m_{h'}} Q_{\mu_{h',t}}(\gamma_{h',t}x+b_{h',t}^1).$
    \end{itemize}
    Observe that, for any $\ell < \omega$, we have $q_\ell(\gamma_{h,t} x + b_{h,t}) = \gamma_{h,t}^2q_\ell(x + \gamma_{h,t}^{-1}b_{h,t})$, and thus $\models Q_{\lambda_{h,t}}(\gamma_{h,t}x + b_{h,t}) \leftrightarrow Q_{\lambda_{h,t}/\gamma_{h,t}^2}(x + \gamma_{h,t}^{-1}b_{h,t})$. In particular, we may assume that $\gamma_{h,t} = \gamma_{h',t'} =1$ for all $t < m_n$ and $t'<m_{h'}$ by making a suitable change of the $\lambda_{h,t}$'s and $\mu_{h',t'}$'s and the parameters (and notice we still have $\lambda_{h,t}, \mu_{h',t'}\in \F_p^\times$). So
    \begin{equation*}
        a \models \bigwedge_{t<m_h} Q_{\lambda_{h,t}}(x+b_{h,t}^2) \wedge \bigwedge_{t<m_{h'}} Q_{\mu_{h',t}}(x+b_{h',t}^1).
    \end{equation*}
    Let $B^*$ and $L_*$ be as in \thref{constant-part} for the sequence $(\bar{b}^i)_{i<n}$, so that, in particular, $B^* \cup \{b_{h,t}^i : (h,t) \in L_*\}$ is a maximally $\F_p$-linearly independent subset of $\bar{b}^i$ for all $i < n$. Let us denote by $(\lambda_s,k_s)_{s < p^{2(\size{B^*}+2\size{L_*}+1)}}$ the quadratic assignment induced by $\{a\} \cup B^* \cup \{b_{h,t}^1 : (h,t) \in L_*\} \cup \{b_{h,t}^2 : (h,t) \in L_*\}$. 

    We may now extend this to another quadratic assignment $(\lambda'_s,k'_s)_{s < p^{2(\size{B} + 3\size{L_0}+1)}}$ compatible with $B^* \cup \{b^1_{h,t} : (h,t) \in L_*\} \cup \{b_{h,t}^2 : (h,t) \in L_*\} \cup \{b^3_{h,t} : (h,t) \in L_*\}$ by adding stipulations for $\beta_\ell(x,b_{h,t}^3)$ for $(h,t) \in L_*$ and $\ell \leq k_{\max}$, such that, for every $h'' < K$ and each $t < m_{h''}$, there is $\ell_{t} \leq k_{\max}$ with $q_{\ell_{t}}(x + b_{h'',t}^3) \neq 0$. We can do this as follows:

    Observe that the values of $q_\ell(x)$, $q_\ell(b)$, and $\beta_\ell(x,b)$ are already determined for all $\ell \leq k_{\max}$ and $b \in \langle B^* \rangle$. To extend this to an assignment covering all elements of $\langle \bar{b}^3 \rangle$, it is enough to declare values of $\beta_\ell(x,b)$ for $b \in \langle \bar{b}^3 \rangle \setminus \langle B^* \rangle$. This can be done by putting conditions on $b_{h,t}^3$ for $(h,t) \in L_*$ since, by our assumption, $B^* \cup \{b_{h,t}^3 : (h,t) \in L_*\}$ generates $\bar{b}^3$.

    First, for each $(h,t) \in L_*$, set $\beta_0(x,b_{h,t}^3)$ arbitrarily such that $q_0(x + b_{h,t}^3) \neq 0$. Let $B_1 := \{b \in \langle \bar{b}^3 \rangle \setminus \langle B^* \rangle : q_0(x + b) = 0\}$. Note that $\size{B_1} < \size{\langle \bar{b} \rangle} = k_{\max}$. If $B_1 = \varnothing$, we are done. Otherwise, pick some arbitrary $b \in B_1$, and choose $\beta_1(x,b_{h,t}^3)$ for $(h,t) \in L_*$ arbitrarily such that $q_1(x + b) \neq 0$. Let $B_2 := \{b \in B_1 : q_1(x + b) = 0\}$. By construction, $\size{B_2} < \size{B_1}$. As $\size{B}$ is finite and this creates a descending chain, this process ends in $\leq k_{\max}$ steps. 
    
    In particular, as our Ramsey argument ensures that the bilinear forms on elements of $\bar{b}^0$ and $\bar{b}^3$ agree up to $k_{\max}$, the quadratic assignment obtained through this process also yields an assignment on $B^* \cup \{b^1_{h,t} : (h,t) \in L_*\} \cup \{b^2_{h,t} : (h,t) \in L_*\} \cup \{b^0_{h,t} : (h,t) \in L_*\}$ preserving the values of the $Q_\lambda$'s. Let $\bar{\tau} = (\bar{\tau}_{h'',t})_{h'' < K,t<m_{h''}}$ be the tuple in $\F_p$ which corresponds to this quadratic assignment, satisfying $\tau_{h'',t''} = \lambda_{h,t}$ for all $(h,t),(h'',t'')$ such that $b_{h,t}=b_{h'',t''}$. We now have two possibilities:

    \underline{Case 1}: $\bigwedge_{h''<K}\bigwedge_{t<m_{h''}} Q_{\tau_{h'',t}}(x + b_{h'',t}) \vdash \psi(x;\bar{b})$.

    Then, as $B^* \cup \{b_{h,t}^0 : (h,t) \in L_*\} \cup \{b_{h,t}^1 : (h,t) \in L_*\} \cup \{b_{h,t}^2 : (h,t) \in L_*\}$ is $\F_p$-linearly independent (\thref{more-independence}), we can apply $(\dagger)$ to find some $a'$ such that
    \begin{equation*}
        a' \models \bigwedge_{h''<K}\bigwedge_{t<m_{h''}} Q_{\tau_{h'',t}}(x+b_{h'',t}^0) \wedge  \bigwedge_{t<m_h'} Q_{\mu_{h',t}}(x + b_{h',t}^1) \wedge \bigwedge_{t<m_{h}} Q_{\lambda_{h,t}}(x+b_{h,t}^2).
    \end{equation*}
    But then $a' \models \psi(x;\bar{b}^0) \wedge \neg \psi(x;\bar{b}^1)$, contradicting our assumption. 

    \underline{Case 2}: $\bigwedge_{h''<K}\bigwedge_{t<m_{h''}} Q_{\tau_{h'',t}}(x + b_{h'',t}) \vdash \neg \psi(x;\bar{b})$.

    Again, as $B \cup \{b_{h,t}^2 : (h,t) \in L_*\} \cup \{b_{h,t}^3 : (h,t) \in L_*\}$ is $\F_p$-linearly independent (\thref{more-independence}), we can apply $(\dagger)$ to find some $a''$ such that
    \begin{equation*}
        a'' \models \bigwedge_{t<m_{h'}} Q_{\mu_{h',t}}(x+b_{h',t}^1) \wedge \bigwedge_{t<m_{h}} Q_{\lambda_{h,t}}(x+b_{h,t}^2) \wedge \bigwedge_{h''<K}\bigwedge_{t<m_{h''}} Q_{\tau_{h'',t}}(x + b_{h'',t}^3).
    \end{equation*}
    But then $a'' \models \psi(x;\bar{b}^2) \wedge \neg \psi(x;\bar{b}^3)$, again a contradiction. 
\end{proof}

\bibliographystyle{amsalpha}
\bibliography{references}

\end{document}